\documentclass[12pt]{article}

\usepackage[british]{babel}
\usepackage[babel]{csquotes}
\usepackage{amsmath}
\usepackage{amssymb}
\usepackage{amsthm}     
\usepackage{amsfonts}   
\usepackage{mathtools}  
\usepackage{mathrsfs}   
\usepackage{bbm}        
\usepackage{ragged2e}	
\usepackage{dsfont}

\usepackage{graphicx}
\usepackage{caption}
\usepackage{subcaption}
\usepackage{float}

\usepackage{tikz}
\usepackage{pgfplots} 
\usepackage{lscape} 

\usepackage{hyperref}
\usepackage{enumitem}
\usepackage{ulem}
\usepackage{url}
\usepackage{eurosym}

\newtheorem{Definition}{Definition}[section]

\newtheorem{Theorem}[Definition]{Theorem}
\newtheorem{Lemma}[Definition]{Lemma}
\newtheorem{Proposition}[Definition]{Proposition}

\newtheorem{Corollary}[Definition]{Corollary}
\newtheorem{Remark}[Definition]{Remark}

\newcommand{\Cov}{\text{Cov}}
\DeclareMathOperator*{\esssup}{ess\,sup}

\def\p{\mathbb{P}}								
\def\E{\mathbb{E}}                              
\def\V{\mathbb{V}}  
\def\T{\mathbb{T}}	

\newcommand\R{\mathbb{R}}
\newcommand\N{\mathbb{N}}
\newcommand\Z{\mathbb{Z}}

\newcommand{\argmax}{\text{argmax}}

\definecolor{mygreen}{RGB}{3,184,0}
\definecolor{mylila}{RGB}{186,0,183}

\newcommand\pt[1]{\text{[#1 \ifnum #1=1{point}\else{points}\fi]}}

\let\BFseries\bfseries\def\bfseries{\BFseries\mathversion{bold}}

\pgfplotsset{compat=1.18}

\usepackage{pifont}

\RequirePackage{amsthm,amsmath,amsfonts,mathrsfs,amssymb,hyperref}
\usepackage{xcolor}
\usepackage{tikz}

\usepackage[T1]{fontenc}
\usepackage{comment}
\DeclareMathAlphabet{\mathdutchcal}{U}{dutchcal}{m}{n}
\SetMathAlphabet{\mathdutchcal}{bold}{U}{dutchcal}{b}{n}
\DeclareMathAlphabet{\mathdutchbcal}{U}{dutchcal}{b}{n}

\def\E{\mathbb{E}}
\def\V{\mathbb{V}}
\def\P{\mathbb{P}}
\def\R{\mathbb{R}}

\usepackage{enumitem}
\setenumerate[1]{label=(\textup{\alph*})}
\setenumerate[2]{label=(\textup{\roman*})}

\newcommand{\Id}{\mathrm{Id}}
\usepackage{microtype}

\title{Persistence Probabilities of a Lévy Fractional Brownian Field with Random Hurst Exponent}
\author{Frank Aurzada and  Sabine Müller}
\date{\today}

\begin{document}

\maketitle

\begin{abstract}

We study the persistence properties of a
Lévy fractional Brownian field indexed by $\mathbb R^d$
whose Hurst exponent is a random variable
rather than a fixed constant.
For each fixed $H\in(0,1)$, it is known that the persistence probability of the Lévy fractional Brownian field with Hurst exponent $H$ below a fixed positive barrier on the symmetric cube $[-T,T]^d$ decays as $T^{-d+o(1)}$ as $T$ tends to infinity,
cf.\ \cite{molchan99}.
We investigate whether this asymptotic behavior
persists when the Hurst exponent is random.
To this end, we establish uniform persistence estimates with respect to the Hurst exponent, implying that the persistence probability retains the decay rate $T^{-d+o(1)}$, independently of the distribution of the random Hurst exponent.
Furthermore, we study the small-barrier
persistence probability and prove that it
decays as $\varepsilon^{d/H_0+o(1)}$
as $\varepsilon\downarrow0$, where $H_0$
denotes the essential supremum of the distribution of the random Hurst exponent.

\end{abstract}



\allowdisplaybreaks

\section{Introduction and Main Results}

Fractional Brownian motion (FBM) is a centered
Gaussian process $(B_t^H)_{t\in \R}$ whose
covariance function is given by
\begin{align*}
    \E[B_t^H B_s^H]
    =\frac12\left(
        |t|^{2H}+|s|^{2H}-|t-s|^{2H}
    \right),
    \qquad s,t\in \R,
\end{align*}
where $H\in(0,1)$ is the Hurst exponent.
 Its mathematical origins go back to Kolmogorov
\cite{kolmogorov1940_wienersche_spiralen},
and it was later popularized by Mandelbrot and
Van Ness \cite{MandelbrotVanNess1968FBM}.
The combination of $H$-self-similarity and
stationary increments makes FBM a particularly
important model for anomalous diffusion
 \cite{metzler2000random,MetzlerJeonCherstvyBarkai2014,
RossoZoia2014FirstPassageAnomalousDiffusion}.
A natural extension to a multidimensional parameter
space is the Lévy fractional Brownian field
$(B_t^H)_{t\in\R^d}$ (FBF)
\cite[Example~8.1.3]{SamorodnitskyTaqqu1994}, named after Lévy, who introduced it in the case $H=1/2$ \cite{Levy1940}. Fix a dimension $d \geq 1$. Then the Lévy fractional Brownian field is a centered,
real-valued Gaussian random field with covariance
function
\begin{align}
    \E[B_t^H B_s^H]
    =\frac12\left(
        \|t\|^{2H}+\|s\|^{2H}
        -\|t-s\|^{2H}
    \right),
    \qquad s,t\in\R^d, \label{eq:Cov_FBF}
\end{align}
where $\|\cdot\|$ denotes the Euclidean norm.
This extension preserves self-similarity and
stationary increments.

A different direction of generalization concerns
the Hurst exponent. From the perspective of applications,
single-particle tracking experiments in biological
systems indicate that anomalous diffusion behavior
can vary considerably between individual
realizations, making models with a single
deterministic Hurst exponent insufficient in
some situations
 \cite{BenelliWeiss2021NJP,SpecknerWeiss2021Entropy,
SadoonWang2018PRE,
CherstvyThapaWagnerMetzler2019MucinHydrogels}.
One approach to incorporating such heterogeneity
is fractional Brownian motion with random exponent
(FBMRE), introduced and systematically analyzed
by Balcerek et al.\ \cite{balcerek2022_FBMre_chaos}.
This model and closely related models have since been studied with regard to
statistical inference
\cite{grzesiek2024_distinguishing_chaos,
AbryDidierOrejolaWendt2026},
Riemann--Liouville type extensions
\cite{woszczek2025_rlFBMre_chaos}
and limit theorems
\cite{bender2024_limit_theorem_arxiv}.
 The persistence properties of FBMRE were
investigated by Aurzada and Müller
\cite{AurzadaMueller2026}, who showed that
the one-sided persistence probability decays as
$T^{-(1-H_0)+o(1)}$, where $H_0$ denotes
the essential supremum of the random
Hurst exponent.
 In the present paper, we combine the two
directions of generalization described above
by considering Lévy fractional Brownian fields
with random Hurst exponent.
Our focus is on the two-sided persistence problem
on the symmetric domain $[-T,T]^d$ rather than
on the one-sided domain $[0,T]^d$.

In this model, the Hurst exponent is sampled
once for each realization of the random field.
 More precisely, let
\begin{align*}
    \{(B_t^H)_{t\in\R^d}:H\in(0,1)\}
\end{align*}
be a family of Lévy fractional Brownian fields
defined on a common probability space, and let
$\mathcal H$ be a $(0,1)$-valued random variable
independent of this family.
We denote the probability measures associated
with the family of fractional Brownian fields
and with the random Hurst exponent by $\P_B$
and $\P_{\mathcal H}$, respectively. Whenever no confusion can arise, in particular whenever the Hurst exponent $H$ is fixed, we simply write $\P = \p_B$.

On the product space equipped with the measure
$\P_{\mathcal H}\otimes\P_B$, we define the
fractional Brownian field with random exponent
(FBFRE) as
 \begin{align*}
    (B_t^{\mathcal H})_{t\in\R^d}.
\end{align*}
For a given value $H$ of the random exponent
$\mathcal H$, the conditional law of the field
is that of a Lévy fractional Brownian field
with Hurst exponent $H$. The unconditional law
is thus a mixture of the laws of fractional
Brownian fields with different Hurst exponents.
In general, neither Gaussianity nor
self-similarity is preserved under this mixture.

In this work, we study the persistence properties
of the FBFRE. For a random field
$(Z_t)_{t\in I}$ with index set $I\subseteq\R^d$
and a level $a\in\R$, the persistence problem
concerns the asymptotic behavior of
\begin{align*}
    \P\bigg(
        \sup_{t\in[-T,T]^d\cap I} Z_t \leq a
    \bigg),
    \qquad \text{as } T\to\infty.
\end{align*}
In many important examples, these probabilities
decay polynomially, i.e.\ as $T^{-\theta+o(1)}$,
and the first goal is to determine the
persistence exponent $\theta$.
For the relevance of persistence questions
in theoretical physics, we refer to the
monograph \cite{metzler2014firstpassage}
and the surveys
\cite{BrayMajumdarSchehr2013Persistence,
Majumdar1999PersistenceNoneq}, and for an
overview of the mathematical literature to the survey
\cite{AurzadaSimon2015Persistence}.

The starting point for our analysis is the
persistence asymptotics for the Lévy fractional
Brownian field with deterministic Hurst exponent.
For every fixed $H\in(0,1)$,
 Molchan \cite{molchan99} proved that
\begin{equation}\label{eqn:molchanT}
    \P_B\bigg(
        \max_{t\in[-T,T]^d} B_t^H \leq 1
    \bigg)
    = T^{-d+o(1)},
    \qquad T\to\infty.
\end{equation}
 A notable feature of this result is that the
persistence exponent depends only on the
dimension $d$ and not on the Hurst exponent $H$.
Nevertheless, the corresponding asymptotic
for a random Hurst exponent does not follow
immediately from \eqref{eqn:molchanT}, since
\eqref{eqn:molchanT} does not provide a uniform
control in $H$ of the $o(1)$ term.
We therefore first establish \emph{uniform} persistence
estimates for fractional Brownian fields with
fixed Hurst exponent, from which our results
on the FBFRE follow as corollaries.

\begin{Theorem}
\label{Thm:Main}
Let $(B_t^H)_{t\in\R^d}$ be a Lévy fractional Brownian
field with Hurst exponent $H\in(0,1)$.
\begin{enumerate}
\item For every compact interval $K\subset(0,1)$,
we have, as $T\to\infty$,
\begin{align*}
    \inf_{H\in K}
    \P_B\bigg(
        \max_{t\in[-T,T]^d}B_t^H\leq1
    \bigg)
    \geq T^{-d+o(1)}.
\end{align*}
\item Further, as $T\to\infty$,
\begin{align*}
    \sup_{H\in(0,1)}
    \P_B\bigg(
        \max_{t\in[-T,T]^d}B_t^H\leq1
    \bigg)
    \leq T^{-d+o(1)}.
\end{align*}
\end{enumerate}
\end{Theorem}

Returning to the FBFRE, the uniform estimates in
Theorem~\ref{Thm:Main} allow us to determine the
asymptotic behavior of its annealed persistence
probability.

\begin{Corollary}
\label{Cor:Main_Random_H}
Let $(B_t^{\mathcal{H}})_{t\in \R^d}$ be
an FBFRE.
Then, as $T\to\infty$, its annealed persistence probability satisfies
\begin{align*}
    \E_{\mathcal H}\bigg[
        \P_B\Big(
            \max_{t\in[-T,T]^d}B_t^{\mathcal H}\leq1
        \Big)
    \bigg]
    =T^{-d+o(1)}.
\end{align*}
\end{Corollary}

Thus, the persistence exponent $d$ remains unchanged
when the Hurst exponent is randomized, independently
of the distribution of $\mathcal H$. Note that while Corollary~\ref{Cor:Main_Random_H} is concerned with the annealed persistence probability, Theorem~\ref{Thm:Main} is a quenched-type result, since it controls the persistence probability for fixed values of the Hurst exponent, uniformly in $H$.

For a Lévy fractional Brownian field with fixed
$H\in(0,1)$, the persistence result in
\eqref{eqn:molchanT} is equivalent, by
self-similarity, to
\begin{equation}\label{eqn:molchaneps}
    \P_B\bigg(
        \max_{t\in[-1,1]^d}B_t^H\leq\varepsilon
    \bigg)
    =\varepsilon^{d/H+o(1)},
    \qquad \varepsilon\downarrow0.
\end{equation}
Since the FBFRE is in general not self-similar,
the corresponding small-barrier problem, where
the spatial domain is kept fixed and the barrier
tends to zero, has to be treated separately.
Unlike the large-domain persistence exponent,
the exponent $d/H$ in \eqref{eqn:molchaneps}
does depend on $H$ and is decreasing in $H$, so that
realizations with larger Hurst exponents contribute
persistence probabilities that decay more slowly.
This suggests that the annealed small-barrier
asymptotics depend on the upper end of the
distribution of $\mathcal H$, namely on its
essential supremum
 \begin{align*}
    H_0:=\esssup\mathcal H,
\end{align*}
i.e.\ $\mathcal H\leq H_0$ almost surely
and, for every $\delta>0$,
$\P_{\mathcal H}(\mathcal H>H_0-\delta)>0.$
Our next result confirms this intuition.

\begin{Corollary}
\label{Cor:Main_Small_Level}
Let $(B_t^{\mathcal{H}})_{t\in \R^d}$ be
an FBFRE.
Then, as $\varepsilon\downarrow0$,
\begin{align*}
    \E_{\mathcal H}\bigg[
        \P_B\Big(
            \max_{t\in[-1,1]^d}
            B_t^{\mathcal H}\leq\varepsilon
        \Big)
    \bigg]
    =\varepsilon^{d/H_0+o(1)}.
\end{align*}
\end{Corollary}

We stress that the randomization of the Hurst exponent has different effects on the two persistence problems in Corollaries~\ref{Cor:Main_Random_H} and~\ref{Cor:Main_Small_Level}: In the large-domain, fixed-barrier problem, the persistence exponent is independent of the randomization. Instead, in the fixed-domain, small-barrier problem, the persistence exponent is determined by the largest exponent in the mixture.

It may also be of interest to allow the Hurst exponent to be equal to $1$, in which case one defines 
\begin{align}
    B_t^1 := \langle t,\xi\rangle, \qquad t\in\R^d, \label{eq:def-B1}
\end{align}
where $\xi\sim\mathcal N(0,\Id_d)$. This is a centered Gaussian field with covariance $\Cov(B_s^1,B_t^1)=\langle s,t\rangle$, i.e.\ the covariance function in \eqref{eq:Cov_FBF} with $H=1$. Accordingly, one may extend the notion of FBFRE to $(0,1]$-valued $\mathcal H$, possibly with an atom at $1$. Since
\begin{align*}
    \mathbb P\bigg(\max_{t\in[-T,T]^d}B_t^1\leq 1\bigg)
=\mathbb P\bigg(\sum_{i=1}^d|\xi_i|\leq T^{-1}\bigg)
\sim C_dT^{-d},
\end{align*}
as $T\to\infty$, for some constant $C_d>0$, both Corollary~\ref{Cor:Main_Random_H} and Corollary~\ref{Cor:Main_Small_Level} readily extend to this setting.

Let us discuss some open problems and generalizations.

\paragraph{Monotonicity in $H$.}
A natural question is whether the persistence
probability of the Lévy fractional Brownian
field exhibits any monotonicity in the Hurst
exponent. More precisely, one may ask whether
the function
\begin{align}
    H\mapsto\P\bigg(
        \max_{t\in[-T,T]^d}B_t^H\leq1
    \bigg) \label{eq:monotonicity}
\end{align}
is monotone for fixed $T>1$, and similarly
for the small-barrier regime.
In the one-dimensional, one-sided setting, monotonicity is known to hold for the
small-barrier problem, i.e.\ for $H\mapsto\P\big(\sup_{t\in[0,1]}B_t^H\leq\varepsilon\big)$
\cite{PerezCendejasPerezSuarez2024}, but fails in general for the fixed-barrier problem,
i.e.\ for $H\mapsto\P\big(\sup_{t\in[0,T]}B_t^H\leq1\big)$ \cite{tang_personal_communication}.
It would therefore be interesting to investigate whether similar phenomena occur for
multidimensional fractional Brownian fields in the two-sided case \eqref{eq:monotonicity}.

\paragraph{Fractional Brownian sheets with random Hurst exponents.}
Another classical extension of fractional Brownian
motion to multidimensional parameter spaces is
the fractional Brownian sheet. It can be defined
in an anisotropic way with Hurst exponents
$(H_1,\ldots,H_d)$. Analogously to our model,
one could randomly sample these exponents
according to a distribution $\P_{\mathcal H}$
on $(0,1)^d$.
For deterministic Hurst exponents, the persistence
probability on the one-sided domain $[0,T]^d$
exhibits a different asymptotic
behavior, namely a decay of the form
$e^{-\theta (\ln (T))^d (1+o(1))}$
rather than $T^{-\theta+o(1)}$;
see \cite{LiShao2004LowerTailGaussianProcesses,
Molchan2008UnilateralSmallDeviations,
Molchan2022PersistenceLamperti}.
The persistence problem for fractional Brownian
sheets with random Hurst exponents seems
particularly interesting, since $\mathcal H$
is now a $d$-dimensional random variable.

\paragraph{Persistence on one-sided domains.}
Another natural question is to study the
persistence probability of the Lévy fractional
Brownian field with random Hurst exponent
on the one-sided cube $[0,T]^d$, or to consider
the corresponding small-barrier problem
on $[0,1]^d$.
In contrast to the symmetric domains considered
in this paper, the persistence asymptotics
on one-sided domains are not yet fully
understood in higher dimensions, even for
fixed Hurst exponents.
In particular, the conjectured persistence
exponent $d(1-H)$ \cite{Molchan2017}
has recently been disproved for sufficiently
small $H$ and sufficiently large $d$
\cite{Novikov2026}.

\paragraph{Other generalizations.}
It would be interesting to investigate whether
our results and techniques extend to other models
with non-constant Hurst exponents. Most prominently,
multifractional Brownian motion
\cite{LevyVehelPeltier1995mBm,StoevTaqqu2006HowRichMBM}
allows the local regularity to vary in time, and
versions with additional randomness in the local
exponent have been studied in
\cite{PapanicolaouSolna2003WaveletKolmogorov,
AyacheTaqqu2005MPRE,
AyacheEsserHamonier2018MPRE,
loboda2021_regular_mfare_spa,
AyacheBouly2022MovingAverageMPRE,
AyacheBouly2023UniformStrongConsistent}.
For multiparameter fields, Richard \cite{Richard2015}
introduced a general fractional Brownian field with
varying Hurst parameter that includes Lévy
fractional Brownian fields with $H \leq 1/2$. Moreover, persistence
probabilities of fractional Lévy fields on spheres,
hyperbolic spaces and more general Riemannian
manifolds have been studied in
\cite{AurzadaHelmer2026Spherical,
AurzadaHelmer2026Hyperbolic}.
Finally, randomizing model parameters is related
to superstatistics
\cite{BeckCohen2003Superstatistics,
Beck2006SuperstatisticalBrownianMotion}
and to further studies of
heterogeneous anomalous diffusion and generalized
diffusion models
\cite{HanKorabelEtAl2020eLife,
KorabelEtAl2021EntropyEndosomes,
BalcerekEtAl2023SwitchingFBM,
SabriXuKrapfWeiss2020PRL,
WangCherstvyChechkinThapaSenoLiuMetzler2020JPA,
WangCherstvyLiuMetzler2020PRE,
CherstvyWangMetzlerSokolov2021PRE,
WangMetzlerCherstvy2022PCCP,
LiangWangMetzlerCherstvy2023PRE}.

\paragraph{Outline.}
The remainder of this paper is structured as
follows. In Section~\ref{sec_LB}, we establish
the uniform lower bound in
Theorem~\ref{Thm:Main}(a).
Section~\ref{sec_UB} is devoted to the proof
of the uniform upper bound in
Theorem~\ref{Thm:Main}(b).
In Section~\ref{sec:proof-small-barrier}, we deduce
Corollaries~\ref{Cor:Main_Random_H} and~\ref{Cor:Main_Small_Level} from
Theorem~\ref{Thm:Main}.
Since the proof of Theorem~\ref{Thm:Main}(b) relies
on several technical estimates, we establish some
of these auxiliary results separately in
Section~\ref{sec:3}.

\section{Lower bound} \label{sec_LB}
In this section, we establish the uniform lower bound stated in Theorem \ref{Thm:Main}(a). We first relate the discrete persistence probability to the location of the maximum and derive estimates for the modulus of continuity to control the discretization error. We then investigate the probability that the maximum of the fractional Brownian field is attained in the interior of the unit cube, uniformly over Hurst exponents in a compact interval $K\subset(0,1)$.

\subsection{A lower bound for discrete persistence probabilities}

We begin by establishing a lower bound for the discrete persistence probability of a $d$-dimensional FBF in terms of the location of its maximum, which will later be used to derive a lower bound for the continuous persistence probability.

Throughout the rest of this paper, for a compact set $S\subseteq\R^d$ and $H\in(0,1)$, we denote by
\begin{align*}
    \tau_S^H:=\argmax_{t\in S}B_t^H
\end{align*}
the position at which $B^H$ attains its maximum on $S$, which is almost surely unique \cite[Lemma~2.6]{KimPollard1990}.
Moreover, to control the discretization error when passing from
the discrete to the continuous setting, we introduce
the modulus of continuity
\begin{align}
    e_k^H := \sup_{\substack{t,s\in[-1,1]^d\\
    \|t-s\|_\infty\leq 1/k}} |B_t^H-B_s^H|,
    \qquad k\in\N.
    \label{eq:modulus_of_continuity}
\end{align}
These quantities will also play a role in the following lemma.

\begin{Lemma}\label{Lem:Helpful_Lower_Bd}
    Let $H\in(0,1)$, $a > 0$ and $n, m \in \N$. Then
    \begin{align}
        (nm+1)^d\cdot \p\left(\max_{t\in \Omega_{n,m}}B_t^H \leq a \right) \geq \p\left( \tau_{[0,1]^d}^H \in (1/3, 2/3)^d\right)- \p\left( e_{nm}^H > an^{-H}\right), \label{Helpful_Lower_Bd}
    \end{align}
    where 
    \begin{align}
        \Omega_{n,m}:= \{k/m: k\in [-nm, nm]^d\cap \Z^d\}. \label{eq:Def_Omega}
    \end{align}
\end{Lemma}

\begin{proof}
         We start by estimating as in the proof of the lower bound of Theorem 1 in \cite{Au18} as follows
        \begin{align*}
            (&nm+1)^d\cdot \p\left(\max_{t\in \Omega_{n,m}}B_t^H \leq a \right) \\ 
          &=(nm+1)^d\cdot \p\left(B_{(k_1/m,...,k_d/m)}^H
\leq a: k_i=-nm,...,nm
\text{ for }i=1,...,d\right)\notag\\
            &\geq \sum_{l_1=0}^{nm}...\sum_{l_d=0}^{nm} \p\left(B_{(k_1/m,...,k_d/m)}^H\leq a: k_i=-nm-l_i,...,2nm-l_i \text{ for }i=1,...,d\right)\notag\\
            &= \sum_{l_1=0}^{nm}...\sum_{l_d=0}^{nm} \p\left( B_{(k_1/m,...,k_d/m)}^H\leq B_{((nm+l_1)/m,...,(nm+l_d)/m)}^H+a: k_1,...,k_d=0,...,3nm\right)\notag\\
            &\geq \p\left( \max_{k\in G_{n,m}}B_{k/m}^H \leq \max_{l\in I_{n,m}}B_{l/m}^H+a\right), 
        \end{align*}
        where we used the stationary increments of the FBF in the third step and the subadditivity of probability measures in the last step, and where we define the sets
        \begin{align*}
            G_{n,m}&:= \{0,...,3nm\}^d,\qquad I_{n,m}:= \{nm,...,2nm\}^d, \qquad A_{n,m}:= G_{n,m}\setminus I_{n,m}.
        \end{align*}
        Since $a>0$ and $A_{n,m}\subseteq[0,3nm]^d\setminus[nm,2nm]^d$, we obtain
        \begin{align*}
            &\p\left( \max_{k\in G_{n,m}}B_{k/m}^H \leq \max_{l\in I_{n,m}}B_{l/m}^H+a\right)\\
            &=  \p\left( \max_{k\in A_{n,m}}B_{k/m}^H \leq \max_{l\in I_{n,m}}B_{l/m}^H+a\right)\\
            &\geq \p\left( \sup_{t\in [0,3nm]^d\setminus [nm,2nm]^d}B_{t/m}^H \leq \max_{l\in I_{n,m}}B_{l/m}^H+a\right)\\
            &\geq \p\left( \sup_{t\in [0,3nm]^d\setminus [nm,2nm]^d}B_{t/m}^H \leq \max_{t\in [nm,2nm]^d}B_{t/m}^H,\ \max_{t\in [nm,2nm]^d}B_{t/m}^H \leq \max_{l\in I_{n,m}}B_{l/m}^H+a\right)\\
            &\geq \p\left( \sup_{t\in [0,3nm]^d\setminus [nm,2nm]^d}B_{t/m}^H \leq \max_{t\in [nm,2nm]^d}B_{t/m}^H\right) - \p\left( \max_{t\in [nm,2nm]^d}B_{t/m}^H - \max_{l \in I_{n,m}}B_{l/m}^H > a\right).
        \end{align*}
        We further proceed by using the self-similarity and the stationary increments of FBF to obtain
        \begin{align*}
            \p\left( \max_{t\in [nm,2nm]^d}B_{t/m}^H - \max_{k \in I_{n,m}}B_{k/m}^H > a\right) &= \p\left( \max_{t\in [0,1]^d}B_t^H - \max_{k \in \{0,...,nm\}^d}B_{k/(nm)}^H > an^{-H}\right)\\
            &\leq \p\left(e_{nm}^H > an^{-H}\right).
        \end{align*}
       For the first term, we note that 
        \begin{align*}
             \p&\left( \sup_{t\in [0,3nm]^d\setminus [nm,2nm]^d}B_{t/m}^H\leq \max_{t\in [nm,2nm]^d}B_{t/m}^H\right)  \\
             &= \p\left( \sup_{t\in [0,3nm]^d\setminus [nm,2nm]^d}B_{t/(3nm)}^H\leq \max_{t\in [nm,2nm]^d}B_{t/(3nm)}^H\right) \\
             &= \p\left( \sup_{t\in [0,1]^d\setminus [1/3,2/3]^d}B_{t}^H\leq \max_{t\in [1/3,2/3]^d}B_{t}^H\right)\\
             &= \p\left( \tau_{[0,1]^d}^H \in [1/3, 2/3]^d\right)\\
             &\geq \p\left( \tau_{[0,1]^d}^H \in (1/3, 2/3)^d\right),
        \end{align*}
        where we used the self-similarity of the FBF and the almost sure uniqueness of the maximizer.
        Piecing everything together, we obtain \eqref{Helpful_Lower_Bd}.
    \end{proof}

    \subsection{Controlling the discretization error}
    
The preceding lemma relates the discrete persistence
probability to the location of the maximum of the
fractional Brownian field and an error term arising
from discretization. We now derive estimates for
this error term using the modulus of continuity
and the Borell--TIS inequality, which we recall in the next lemma, in the version of \cite[Theorem~2.5.8]{GineNickl2021}.

\begin{Lemma}\label{Borell-TIS}
    Let $(X_t)_{t\in \T}$ be a separable centered Gaussian process on the index set $\T$ with $M:=\sup_{t\in \T}|X_t|$ a.s.\ finite and let $\sigma^2_\T := \sup_{t\in \T}\E\left[X_t^2\right]$. Then $\E[M] < \infty$ and $\sigma_\T < \infty$. Moreover, for each $u \geq 0$,
    \begin{align*}
        \p\left(M -\E[M]> u \right) \leq e^{-\frac{u^2}{2\sigma_\T^2}}\quad \text{and} \quad
    \p\left(M -\E[M]< -u \right) \leq e^{-\frac{u^2}{2\sigma_\T^2}}.
    \end{align*}
\end{Lemma}

To apply the Borell--TIS inequality, we need upper bounds
on the expected suprema of Gaussian processes. For this
purpose, we recall Dudley's entropy bound from \cite[Theorem~1.3.3]{AdlerTaylor2007}.

\begin{Lemma}\label{Lem:Dudley} 
Let $(X_t)_{t\in \T}$ be a separable centered Gaussian process,
where $\T$ is an index set, and let
$d_X$ denote its canonical pseudometric, i.e.
\begin{align*}
    d_X(t,s)
    := \left(\E\left[(X_t-X_s)^2\right]\right)^{1/2},
    \qquad s,t\in \T.
\end{align*}
Suppose that
\begin{align*}
    D:= \sup_{t, s \in \T}d_X(t,s) < \infty.
\end{align*}
Then 
\begin{align*}
    \E\left[\sup_{t, s \in \T}(X_t-X_{s}) \right]\leq C\int_0^D \sqrt{\ln(N(\varepsilon, d_X, \T))}d\varepsilon,
\end{align*}
for some universal constant $C > 0$, where $N(\varepsilon, d_X,\T)$ denotes the covering number, i.e.\ the minimum number of balls with radius $\varepsilon$ with respect to $d_X$ needed to cover $\T$.
\end{Lemma}

Using Dudley's theorem, we establish an upper bound for the expected modulus of
continuity, which will allow us to control the discretization
error by means of the Borell--TIS inequality. In particular, we keep
track of the explicit dependence on the Hurst exponent $H$,
as this will be essential later.

\begin{Lemma}
\label{Lem:Exp_Discretisation_Error}
    Let $k\in\N$ and $H\in(0,1)$. For the modulus of
    continuity $e_k^H$ defined in
    \eqref{eq:modulus_of_continuity}, we have, for some constant $C>0$ depending only on $d$,
    \begin{align*}
        \E[e_k^H]\leq Ck^{-H}
        \sqrt{\ln(k)+\frac{1}{H}}.
    \end{align*}
\end{Lemma}

\begin{proof}
    We define the increment process
    \begin{align*}
        X_{(t, t')}^H := B_t^H - B_{t'}^H,
    \end{align*}
    for $(t, t')\in \T_k$, where $\T_k$ is defined as the index set 
    \begin{align*}
        \T_k := \{(t, t')\in [-1,1]^{d}\times [-1,1]^d: \|t-t'\|_\infty \leq 1/k\}.
    \end{align*}
    Then
    \begin{align}
        e_k^H = \sup_{(t,t')\in \T_k}\big|X_{(t,t')}^H\big| 
         \leq \sup_{(t,t'), (s,s')\in \T_k}\left(X_{(t,t')}^H-X_{(s,s')}^H \right). \label{Lem:Discret_1}
    \end{align}
    Since $X^H$ is Gaussian with zero mean, we can apply Dudley's theorem (Lemma~\ref{Lem:Dudley}) to estimate the expectation of $e_k^H$. The canonical pseudometric for $X^H$ is
    \begin{align*}
        d_X((t,t'), (s,s')) := \E\left[ \left(X_{(t,t')}^H-X_{(s,s')}^H \right)^2\right]^{1/2}.
    \end{align*}
  We can use the triangle inequality in $L^2$ to estimate
  \begin{align*}
        d_X((t,t'), (s,s')) &= \left\| (B_t^H-B_{t'}^H) - (B_s^H - B_{s'}^H) \right\|_{L^2}\\
        &\leq \left\| B_t^H-B_{t'}^H\right\|_{L^2} + \left\|B_s^H - B_{s'}^H \right\|_{L^2}\\
        &= \|t-t'\|^{H} + \|s-s'\|^H \\
        &\leq \sqrt{d} \|t-t'\|_\infty^{H} + \sqrt{d}\|s-s'\|_\infty^H\\
        &\leq 2\sqrt{d}k^{-H} =: D_k,
    \end{align*}
    where we used the stationary increments of the FBF in the third step.
    Using the inequality (\ref{Lem:Discret_1}), taking expectations and applying Dudley (Lemma \ref{Lem:Dudley}) to $X^H$ gives us
    \begin{align}
        \E[e_k^H]\leq c_1 \int_0^{D_k}\sqrt{\ln(N(\varepsilon, d_X, \T_k))}\ d\varepsilon, \label{Dudley}
    \end{align}
    where  $c_1 > 0$ is the universal constant from Lemma \ref{Lem:Dudley}.
    We now need to find a valid upper bound for the covering number $N(\varepsilon, d_X, \T_k)$. To do so, we note that we have for $(t, t'), (s, s')\in [-1,1]^{2d}$ with similar estimations as before,
    \begin{align*}
        d_X((t,t'), (s,s')) &= \left\| (B_t^H-B_{t'}^H) - (B_s^H - B_{s'}^H) \right\|_{L^2}\\
        &= \left\| (B_t^H-B_{s}^H) - (B_{t'}^H - B_{s'}^H) \right\|_{L^2}\\
        &\leq \sqrt{d}\left( \|t-s\|_\infty^H + \|t'-s'\|_\infty^H\right)\\
        &\leq 2\sqrt{d}\|(t,t')-(s,s')\|_\infty^H.
    \end{align*}
    Hence for $(t, t'), (s, s')\in [-1,1]^{2d}$ with $\|(t,t')-(s,s')\|_\infty\leq \delta$ for some $\delta > 0$, we have
    \begin{align*}
        d_X((t,t'), (s,s')) &\leq 2\sqrt{d}\delta^H.
    \end{align*}
    That means that $2\sqrt{d}\delta^H \leq \varepsilon$ implies that $d_X((t,t'), (s,s')) \leq \varepsilon$. Let us therefore choose
    \begin{align*}
        \delta := \left( \frac{\varepsilon}{2\sqrt{d}}\right)^{1/H}.
    \end{align*}
    To estimate the covering numbers, it is sufficient to
use the inclusion $\T_k\subseteq[-1,1]^{2d}$. A $\delta$-covering in $\|\cdot\|_\infty$ of $[-1,1]^{2d}$
is possible with at most
$\big\lceil \frac{2}{\delta}\big\rceil^{2d}$ balls.
Indeed, each coordinate interval $[-1,1]$ can be
partitioned into at most $\lceil 2/\delta\rceil$
subintervals of length at most $\delta$.
Taking Cartesian products yields a covering of
$[-1,1]^{2d}$ by at most
$\big\lceil \frac{2}{\delta}\big\rceil^{2d}$
cubes, each of which is contained in a
$\|\cdot\|_\infty$-ball of radius $\delta$. With that, we can estimate
    \begin{align*}
        N(\varepsilon, d_X, \T_k) \leq \bigg\lceil \frac{2}{\delta}\bigg\rceil^{2d}  \leq \left( 1+ 2\left( \frac{\varepsilon}{2\sqrt{d}}\right)^{-1/H}\right)^{2d} = \left( 1+ 2\left(\frac{2\sqrt{d}}{\varepsilon} \right)^{1/H}\right) ^{2d}.
    \end{align*}
    Since the entropy integral in \eqref{Dudley} only involves
values of $\varepsilon\in(0,D_k]$, we may restrict ourselves
to $\varepsilon\leq D_k = 2\sqrt{d}k^{-H} \leq 2\sqrt{d}$, so that we can estimate
    \begin{align*}
         N(\varepsilon, d_X, \T_k) \leq 3^{2d}\left( \frac{2\sqrt{d}}{\varepsilon}\right)^{2d/H}.
    \end{align*}
Inserting this into \eqref{Dudley}, we obtain
\begin{align*}
    \E[e_k^H]
    &\leq c_1 \int_0^{D_k}
    \sqrt{2d\ln(3)+\frac{2d}{H}
    \ln\left(2\sqrt{d}\varepsilon^{-1}\right)}
    \,d\varepsilon.
\end{align*}
We now substitute $\varepsilon=D_k u$ and use
$D_k=2\sqrt{d}k^{-H}$. This yields
\begin{align*}
    \E[e_k^H]
    &\leq c_1D_k\int_0^1
    \sqrt{2d\ln(3)+\frac{2d}{H}
    \ln\left(\frac{2\sqrt{d}}{D_k u}\right)}
    \,du\\
    &=c_12\sqrt{d}k^{-H}
    \int_0^1
    \sqrt{2d\ln(3)+2d\ln(k)
    +\frac{2d}{H}\ln(u^{-1})}
    \,du.
\end{align*}
Since $\sqrt{\cdot}$ is concave, Jensen's inequality yields    \begin{align*}
        \E[e_k^H]&\leq c_12\sqrt{d}k^{-H}\sqrt{2d\ln(3) + 2d\ln(k) + \frac{2d}{H}\int_0^1 \ln\left( \frac{1}{u}\right)\ du}.
    \end{align*}
Since $\int_0^1 \ln(1/u)du = 1$ we have
    \begin{align*}
        \E[e_k^H]&\leq c_12\sqrt{d}k^{-H}\sqrt{2d\ln(3) + 2d\ln(k) + \frac{2d}{H}}\\
        &\leq c_12\sqrt{d}k^{-H}\sqrt{2d}\sqrt{\frac{\ln(3)}{H} + \ln(k) + \frac{1}{H}}\\
        &\leq c_12\sqrt{d}k^{-H}\sqrt{2d} \sqrt{1+\ln(3)}\sqrt{\ln(k) + \frac{1}{H}}\\
        &\leq Ck^{-H}\sqrt{\ln(k)+\frac{1}{H}}
    \end{align*}
    for some constant $C > 0$ that only depends on $d$.
\end{proof}
Using the previous estimate for the expected modulus of
continuity, we now apply the Borell--TIS inequality to
obtain an exponential bound for the discretization error, defined in \eqref{eq:modulus_of_continuity}.

\begin{Lemma}
\label{Lem:Discretisation_Error}
Let $0<H<1$, $n,m\in\N$ and $a>0$.
Suppose that
\begin{align*}
    C m^{-H}
    \sqrt{\ln(nm)+\frac{1}{H}}
    \leq \frac{a}{2},
\end{align*}
where $C>0$ is the constant from
Lemma~\ref{Lem:Exp_Discretisation_Error}.
Then
\begin{align*}
    \P\left(e_{nm}^H>a n^{-H}\right)
    \leq
    \exp\left(
        -\frac{a^2m^{2H}}{8d^H}
    \right).
\end{align*}
\end{Lemma}

\begin{proof}
    By Lemma~\ref{Lem:Exp_Discretisation_Error},
    we have
    \begin{align*}
        \E[e_{nm}^H]
        &\leq
        C(nm)^{-H}
        \sqrt{\ln(nm)+\frac{1}{H}}\leq \frac{a}{2}n^{-H}.
    \end{align*}
    Consequently,
    \begin{align*}
        \P\left(e_{nm}^H>a n^{-H}\right) &= \P\left(e_{nm}^H-\E[e_{nm}^H]>a n^{-H}-\E[e_{nm}^H]\right)\leq
        \P\left(
            e_{nm}^H-\E[e_{nm}^H]
            >\frac{a}{2}n^{-H}
        \right).
    \end{align*}
    We apply Lemma~\ref{Borell-TIS} to the
    centered Gaussian process
    \begin{align*}
        X_{(t,s)}^H=B_t^H-B_s^H
    \end{align*}
    indexed by
    \begin{align*}
        \T_{nm}
        :=
        \left\{
        (t,s)\in[-1,1]^d\times[-1,1]^d:
        \|t-s\|_\infty\leq\frac{1}{nm}
        \right\}.
    \end{align*}
Since
\begin{align*}
    \sigma_{\T_{nm}}^2
    &:= \sup_{(t,s)\in\T_{nm}}\E[(X_{(t,s)}^H)^2]= \sup_{(t,s)\in\T_{nm}}\|t-s\|^{2H}
    \leq d^H(nm)^{-2H},
\end{align*}
    Borell--TIS yields
    \begin{align*}
        \P\left(e_{nm}^H>a n^{-H}\right)
        &\leq
        \exp\left(
            -\frac{a^2n^{-2H}}
            {8d^H(nm)^{-2H}}
        \right)=
        \exp\left(
            -\frac{a^2m^{2H}}{8d^H}
        \right). \qedhere
    \end{align*}
\end{proof}

\subsection{Interior maxima for Hurst exponents in compact intervals}

In view of \eqref{Helpful_Lower_Bd}, it remains to establish
a uniform lower bound for the probability that the maximizer
lies in the interior cube $(1/3,2/3)^d$, since the
discretization error can be controlled using
Lemma~\ref{Lem:Discretisation_Error}.

\begin{Lemma}\label{Cor:Lower_Semicont}
For every compact interval $K\subset(0,1)$, there exists a
constant $C_K>0$ such that
\begin{align*}
    \inf_{H\in K}
    \p\left(\tau_{[0,1]^d}^H\in(1/3,2/3)^d\right)
    \geq C_K.
\end{align*}
\end{Lemma}

\begin{proof}[Sketch of proof]
The statement follows from the following two standard facts, since a lower semicontinuous function attains its minimum on
the compact set $K$.

\textit{Fact 1: The map $H\mapsto\p(\tau_{[0,1]^d}^H\in(1/3,2/3)^d)$
is lower semicontinuous on $(0,1)$.}
Let $H_n\to H\in(0,1)$. Since the increments of $B^{H_n}$ are centered Gaussian with variance $\|t-s\|^{2H_n}$ and $H_n$ is bounded away from zero, one easily verifies that the processes $B^{H_n}$ satisfy the moment condition of the Kolmogorov--Chentsov criterion uniformly in $n$. Hence, the laws of $B^{H_n}$
are tight in $C([0,1]^d)$, see Lemma~\ref{lem:kolmogorov-chentsov} below. Since the maximizer of $B^H$
on $[0,1]^d$ is almost surely unique
\cite[Lemma~2.6]{KimPollard1990}, the continuous mapping theorem
yields $\tau_{[0,1]^d}^{H_n}\Rightarrow\tau_{[0,1]^d}^{H}$.
Since $(1/3,2/3)^d$ is open, the
Portmanteau theorem then yields the lower semicontinuity.

\textit{Fact 2: For every $H\in(0,1)$, we have
$\p(\tau_{[0,1]^d}^H\in(1/3,2/3)^d)>0$.}
This follows from the support theorem
\cite[Lemma~5.1 and Theorem~2.1]{vanderVaartvanZanten2008}
together with the construction of a suitable function in the
reproducing kernel Hilbert space of $B^H$, similar to
Lemmas~\ref{lem:rkhs-interior} and~\ref{lem:positive-interior-maximum} below.
\end{proof}

\subsection{Proof of the lower bound}

\begin{proof}[Proof of (a) in Theorem \ref{Thm:Main}]
    Let $K=[H_1,H_2]\subset(0,1)$.
    We will show that
    \begin{align*}
        \inf_{H\in K}\p\left(\max_{t\in[-T,T]^d}B_t^H\leq1\right)\geq T^{-d+o(1)},
    \end{align*}
    as $T \rightarrow \infty$. Throughout the proof, let $H\in K$
    and let us denote $n:=\lceil T\rceil$ and
    \begin{align*}
        M_n^H:=\max_{t\in[-n,n]^d}B_t^H,\qquad
        \Tilde{M}_{n,m}^H:=\max_{k\in\Omega_{n,m}}B_k^H,
    \end{align*}
    with $\Omega_{n,m}$ as in \eqref{eq:Def_Omega}.
    We have
    \begin{align}
        \p\left(\max_{t\in[-T,T]^d}B_t^H\leq1\right)
        &\geq \p\left(M_n^H\leq1\right)\notag\\
        &\geq \p\left(\Tilde{M}_{n,m}^H\leq1/2,\ M_n^H-\Tilde{M}_{n,m}^H\leq1/2\right)\notag\\
        &\geq \p\left(\Tilde{M}_{n,m}^H\leq1/2\right)-\p\left(M_n^H-\Tilde{M}_{n,m}^H>1/2\right)\notag\\
        &\geq \p\left(\Tilde{M}_{n,m}^H\leq1/2\right)-\p\left(e_{nm}^H>n^{-H}/2\right),
        \label{Cont_to_Diskret}
    \end{align}
    where we used the self-similarity of the FBF and
    the definition of $e_{nm}^H$ in
    \eqref{eq:modulus_of_continuity} in the last step.
    For $\ln(n)\geq1$, we set
$m:=\Big\lceil(\ln(n))^{\frac1{H_1}}\Big\rceil$.
Then $(\ln(n))^{\frac1{H_1}}
\leq m
\leq(\ln(n))^{\frac1{H_1}}+1
\leq2(\ln(n))^{\frac1{H_1}}$.
To verify the assumption of
Lemma~\ref{Lem:Discretisation_Error} with $a=1/2$,
we estimate
    \begin{align*}
        c_1m^{-H}\sqrt{\ln(nm)+\frac1H}
        &\leq c_1(\ln(n))^{-\frac H{H_1}}\sqrt{\ln\left(2n(\ln(n))^{\frac1{H_1}}\right)+\frac1H}\\
        &\leq c_1(\ln(n))^{-1}\sqrt{\ln\left(2n(\ln(n))^{\frac1{H_1}}\right)+\frac1{H_1}}\\
        &\leq c_1\frac{\sqrt{\ln(2n)+\frac1{H_1}\ln(\ln(n))+\frac1{H_1}}}{\ln(n)}
        \leq\frac14,
    \end{align*}
where $c_1$ is the constant $C$ from Lemma~\ref{Lem:Exp_Discretisation_Error}, and where we used $H\geq H_1$. The last inequality holds
for all $n\geq n_0$ for some $n_0$ depending only on
$d$ and $H_1$.
Hence, the assumption of
Lemma~\ref{Lem:Discretisation_Error} is satisfied
uniformly in $H\in K$ for all $n\geq n_0$.
Applying the lemma yields
    \begin{align}
        \p\left(e_{nm}^H>n^{-H}/2\right)
        \leq e^{-c_2m^{2H}}
        \leq e^{-c_2(\ln(n))^{\frac{2H}{H_1}}}
        \leq e^{-c_2(\ln(n))^2}
        \label{Cont_to_Discrete_part1}
    \end{align}
  for some constant $c_2>0$ depending only on $d$,
where we again used $H\geq H_1$ in the last inequality.
  We proceed by estimating the first probability
    in \eqref{Cont_to_Diskret} by applying
    Lemma~\ref{Lem:Helpful_Lower_Bd}, which yields
    \begin{align}
        \p\left(\Tilde{M}_{n,m}^H\leq1/2\right)
        \geq
        \frac{\p\left(\tau_{[0,1]^d}^H\in(1/3,2/3)^d\right)-\p\left(e_{nm}^H>n^{-H}/2\right)}{(nm+1)^d}. \label{eq:cor2.12}
    \end{align}
    We already have an upper bound for the second
    probability from \eqref{Cont_to_Discrete_part1}.
   It remains to find a uniform lower bound
    for the first probability.
    By Lemma~\ref{Cor:Lower_Semicont} we have that
    \begin{align}
        \inf_{H\in K}\p\left(\tau_{[0,1]^d}^H\in(1/3,2/3)^d\right)\geq c_3
        \label{Cont_to_discrete_part3}
    \end{align}
    for some constant $c_3>0$.
     Combining \eqref{Cont_to_Diskret},
    \eqref{Cont_to_Discrete_part1}, \eqref{eq:cor2.12}
    and \eqref{Cont_to_discrete_part3}
    we arrive at
    \begin{align*}
        \inf_{H\in K}\p\left(\max_{t\in[-T,T]^d}B_t^H\leq1\right)
        &\geq
        \frac{c_3-e^{-c_2(\ln(n))^2}}{\left(2n(\ln(n))^{\frac1{H_1}}+1\right)^d}
        -e^{-c_2(\ln(n))^2}
        \geq n^{-d+o(1)}.
    \end{align*}
    Since $n=\lceil T\rceil\sim T$, this implies the claim in Theorem \ref{Thm:Main} (a).
\end{proof}

\section{Upper bound} \label{sec_UB}

To prove the upper bound in Theorem~\ref{Thm:Main}
uniformly in $H\in(0,1)$, we divide the
$(T,H)$-parameter space into five regions.
For this purpose, define, for $T>e$,
\begin{align}
        f(T):=\delta\frac{\ln(\ln(T))}{\ln(T)},
    \qquad \delta\in(1/4,1), \label{def:f}
\end{align}
and
\begin{align}
    g(H):=(1-H)^{-1/(2H)}. \label{def:g}
\end{align}
The function $g$ is chosen such that
$g(H)^{-H}=\sqrt{1-H}$, a property that will be useful
in the following. Moreover, let $0<H_1<1/2<H_2<1$ be fixed constants, where $H_2$ is chosen sufficiently close to $1$ and $n_0\in\N$ sufficiently large such that Lemmas~\ref{Lem:First_Upper_Bound_H_close_1} and \ref{lem:interior-maximizers} apply for all $H\in(H_2,1)$ and $n\geq n_0$.
For $T$ sufficiently large such that $0 < f(\lfloor T\rfloor)<H_1$, we distinguish
the following five regions:
\[
\begin{aligned}
    \mathcal A_1 &:= \{(T,H): 0<H<f(\lfloor T\rfloor)\},\\
    \mathcal A_2 &:= \{(T,H): f(\lfloor T \rfloor)\leq H<H_1\},\\
    \mathcal A_3 &:= \{(T,H): H_1\leq H\leq H_2\},\\
    \mathcal B   &:= \left\{(T,H): H_2<H<1,\,
                    g(H)\leq \frac{T}{n_0}\right\},\\
    \mathcal C   &:= \left\{(T,H): H_2<H<1,\,
                    g(H)>\frac{T}{n_0}\right\}.
\end{aligned}
\]

\begin{figure}[H]
    \centering
    \includegraphics[width=0.8\textwidth]{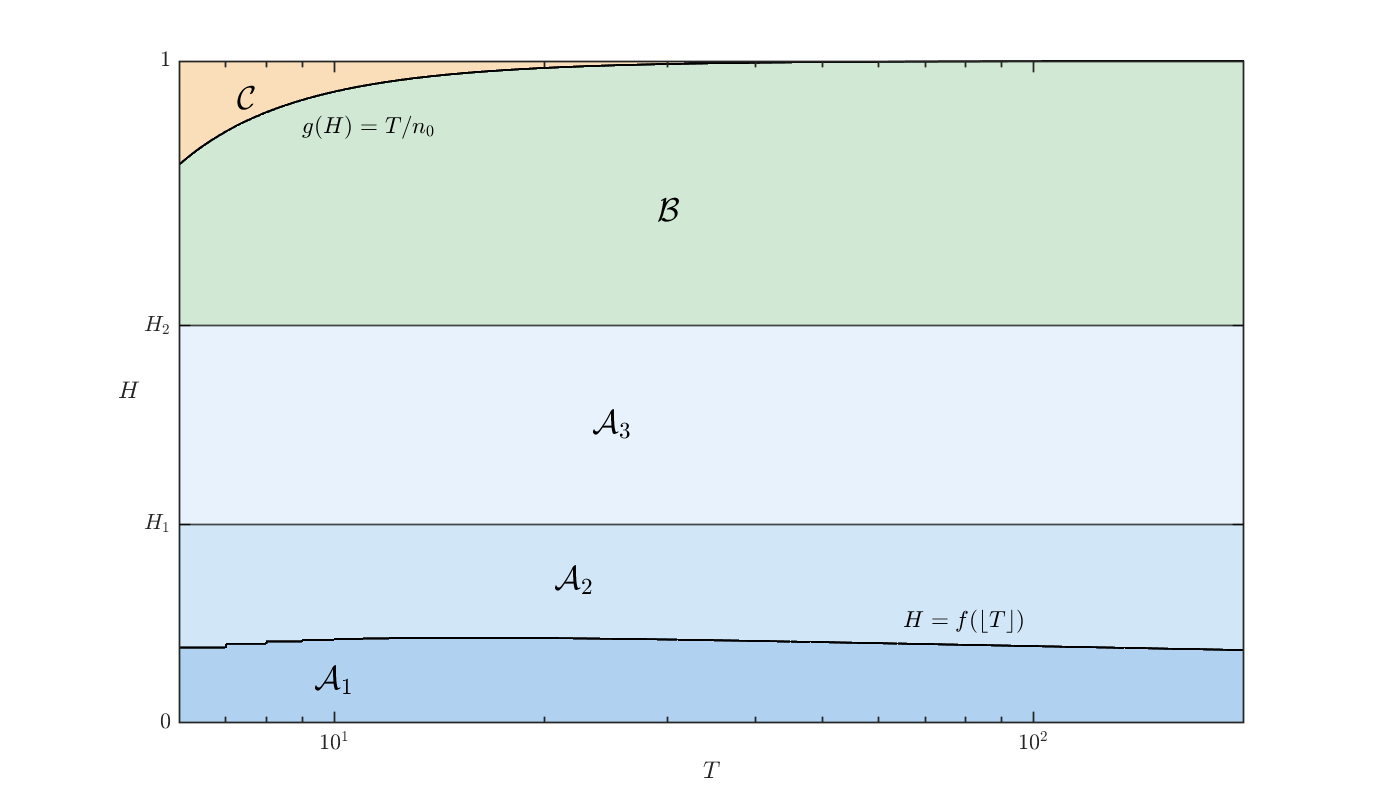}
    \caption{Schematic decomposition of the $(T,H)$-parameter space.}
    \label{fig:proof-upper-bound}
\end{figure}

In the region $\mathcal A := \mathcal A_1 \cup \mathcal A_2 \cup \mathcal A_3$, we use
a standard change-of-measure argument on
the integer lattice, combined with different
lower bounds for the discrete persistence
probability.
In region $\mathcal B$, we use a modified
change-of-measure argument at the barrier
$\sqrt{1-H}$. By self-similarity, this
corresponds to a stretched lattice with
spacing $g(H)$.
Finally, in region $\mathcal C$, we obtain the upper
bound directly from the values of FBF at
symmetric points.
The resulting decomposition of the parameter
space is illustrated in
Figure~\ref{fig:proof-upper-bound}.

Throughout the rest of this paper, we use the integer lattices
\begin{align*}
    T_n := [-n,n]^d\cap\Z^d
    \qquad\text{and}\qquad
    \Tilde{T}_n := T_n\setminus\{0\},
    \qquad n\in\N. 
\end{align*}

\subsection{The Case \texorpdfstring{$\mathcal A$}{A}}

We first show a discrete upper bound at
barrier zero. The argument refines the
approach of Aurzada and Buck \cite{Au18}
and relies on the stationary increments of FBF.

\begin{Lemma}
\label{Lem:First_Upper_Bound}
Let $H\in(0,1)$ and $n\in\N$. 
Then
\[
    \p\left(\max_{k\in T_n}B_k^H\leq 0\right)
    \leq n^{-d}.
\]
\end{Lemma}

\begin{proof}
    We estimate the discrete
persistence probability at barrier zero as follows.
\begin{align*}
    n^d\cdot \p&\left(\max_{k\in T_n}B_k^H\leq 0\right)\\
   &= n^d\cdot \p\left(B_{(k_1,\ldots,k_d)}^H\leq 0:
k_i=-n,...,n
\text{ for }i=1,\ldots,d\right)\\
    &\leq \sum_{l_1=1}^n\cdots\sum_{l_d=1}^n
    \p\left(B_{(k_1,\ldots,k_d)}^H\leq 0:
    k_i=-l_i,\ldots,n-l_i
    \text{ for }i=1,\ldots,d\right)\\
    &= \sum_{l_1=1}^n\cdots\sum_{l_d=1}^n
    \p\left(B_{(k_1,\ldots,k_d)}^H
    \leq B_{(l_1,\ldots,l_d)}^H:
    k_i=0,\ldots,n \text{ for }i=1,\ldots,d\right)\\
    &= \sum_{l_1=1}^n\cdots\sum_{l_d=1}^n
    \p\left(\tau_{[0,n]^d\cap\Z^d}^H
    =(l_1,\ldots,l_d)\right)\\
    &\leq 1.
\end{align*}
Here, we used the stationary increments of the FBF
in the third step and the disjointness of the events $\{\tau^H_{[0,n]^d\cap\Z^d}=(l_1,\ldots,l_d)\}$ in the last step.
\end{proof}

The preceding lemma provides an upper bound
for the discrete persistence probability at
barrier zero. To obtain an estimate for
barrier one, we use a change-of-measure
argument based on a suitable shift in the
reproducing kernel Hilbert space.
For our purposes, it is important to control
the norm of this shift uniformly in $n$,
with an explicit dependence on $H$. This leads to the following estimate for the discrete persistence probability at barrier one.

\begin{Lemma}
\label{prop:change-of-measure}
Let $H\in(0,1)$ and $n\in\N$. Define
\[
    p_n^H:=
    \P\left(
        \max_{k\in T_n}B_k^H\leq1
    \right).
\]
Then there exists a constant $C>0$, depending
only on $d$, such that
\[
     p_n^H \leq n^{-d}\exp\left(\sqrt{\frac{2C\ln(1/p_{n}^H)}{1-H}}+\frac{C}{2(1-H)}\right).
\]
\end{Lemma}

\begin{proof}
First of all, we note that, because of $B_0^H = 0$, we have
\begin{align*}
    p_n^H = \P\left(
        \max_{k\in T_n}B_k^H\leq1
    \right) = \P\left(
        \max_{k\in \Tilde{T}_n}B_k^H\leq1
    \right).
\end{align*}
   We want to apply Proposition~3 in \cite{Au18} (see Proposition~1.6 in \cite{aurzadaDereich2013AIHP427} for the original statement, which contains a small error, and the proof) to the discretely sampled fractional Brownian field $\big(B_k^H\big)_{k\in \Tilde{T}_{n}}$.
This is a centered Gaussian vector in $\R^{| \Tilde{T}_n|}$ with covariance kernel
\[
K^H(s,t):=\E[B_s^H B_t^H],\qquad s,t\in \Tilde{T}_{n}.
\]
Let $\mathscr{H}_{n}^H$ denote the reproducing kernel Hilbert space (RKHS) associated with
$\big(B_t^H\big)_{t\in \Tilde{T}_{n}}$, i.e.\ the linear span of $\{K^H(t,\cdot): t\in \Tilde{T}_{n}\}$
equipped with the inner product
\[
\langle K^H(s,\cdot),K^H(t,\cdot)\rangle_{\mathscr H^{H}_{n}} = K^H(s,t),
\qquad s,t\in \Tilde{T}_{n}.
\]
Let $e_1,\ldots,e_d$ denote the standard basis vectors
of $\R^d$. We set
\begin{align*}
    h^H(k) := \sum_{i=1}^d (K^H(e_i, k)+K^H(-e_i,k)),\qquad
    \kappa_n^H:=\inf_{k\in \Tilde{T}_n} h^H(k),
\end{align*}
and estimate
\begin{align*}
    h^H(k) &= \frac{1}{2}\sum_{i=1}^d\left(2\|e_i\|^{2H}+2\|k\|^{2H}-\|k-e_i\|^{2H} -\|k+e_i\|^{2H}\right)\\
    &= d+d\|k\|^{2H} - d\left(\frac{1}{2d}\sum_{i=1}^d\left(\|k-e_i\|^{2H}+\|k+e_i\|^{2H}\right)\right)\\
    &\geq d+d\|k\|^{2H}-d\left(\frac{1}{2d}\sum_{i=1}^d\left(\|k-e_i\|^{2}+\|k+e_i\|^{2}\right)\right)^H\\
    &= d + d\|k\|^{2H} - d(\|k\|^2+1)^H \\
    &= d + d\|k\|^{2H} -d\|k\|^{2H}(1+\|k\|^{-2})^H,
\end{align*}
where we used the concavity of
the function $x\mapsto x^H$ for $H\in(0,1)$ in the third step and the parallelogram law $\|k-e_i\|^2+\|k+e_i\|^2=2\|k\|^2+2$ in the fourth step.
Since a differentiable concave function
$u:(0,\infty)\rightarrow \R$ satisfies $u(x)\leq u(a)+u'(a)(x-a)$
for all $x,a\in(0,\infty)$,
we can apply this inequality to $u(x)=x^H$
at $a=1$ to obtain
$(1+\|k\|^{-2})^H\leq1+H\|k\|^{-2}$,
which yields
\begin{align*}
    h^H(k)
    &\geq d+d\|k\|^{2H}- d\|k\|^{2H}(1+H\|k\|^{-2}) \geq  d(1-H),
\end{align*}
where the last inequality follows from
$\|k\|\geq1$ and $H\in(0,1)$.
Consequently, $\kappa_n^H\geq d(1-H)>0$. 
Define
\[
g^{H}_{n}(k):=\frac{1}{\kappa_n^H}\,h^H(k),\qquad k\in \Tilde{T}_{n}.
\]
Then $g^{H}_{n}\in\mathscr H^{H}_{n}$ and $g^{H}_{n}(k)\ge 1$ for all $k\in \Tilde{T}_n$.
Moreover,
\begin{align*}
     \|g_n^H\|_{\mathscr H_n^H}^2
    &=
    \frac{1}{(\kappa_n^H)^2}\|h^H\|_{\mathscr H_n^H}^2 \\
    &=
    \frac{1}{(\kappa_n^H)^2}
    \left\|
        \sum_{i=1}^d
        \left(
            K^H(e_i,\cdot)+K^H(-e_i,\cdot)
        \right)
    \right\|_{\mathscr H_n^H}^2 \\
    &=\frac{1}{(\kappa_n^H)^2}\left( \sum_{i,j = 1}^d K^H(e_i, e_j) + K^H(e_i, -e_j) + K^H(-e_i, e_j) + K^H(-e_i, -e_j)\right).
\end{align*}
We note that for $i=j$ we have
\begin{align*}
    K^H(e_i, e_i) &= K^H(-e_i, -e_i) = 1 \\
   \text{and}\quad K^H(e_i, -e_i) &= K^H(-e_i, e_i) = \frac{1}{2}(2-2^{2H}) = 1-2^{2H-1},
\end{align*}
and for $i\neq j$, because of $\|e_i-e_j\| = \|e_i + e_j\| = \sqrt{2}$, we have
\begin{align*}
    K^H(e_i, e_j) = K^H(e_i, -e_j) = K^H(-e_i, e_j) = K^H(-e_i, -e_j) = 1-2^{H-1}.
\end{align*}
Therefore,
\begin{align*}
    \|g_n^H\|^2_{\mathscr{H}_n^H} &= \frac{1}{(\kappa_n^H)^2}\left( \sum_{i=1}^d 2(2-2^{2H-1}) + \sum_{\substack{i,j=1\\ i\neq j}}^d4(1-2^{H-1})\right) \\
    &= \frac{1}{(\kappa_n^H)^2}\left( 4d(1-2^{2H-2}) + 4d(d-1)(1-2^{H-1})\right).
\end{align*}
Using the inequality $1-e^{-x}\leq x$, we get
\begin{align*}
    4(1-2^{2H-2}) &= 4(1-e^{-2\ln(2)(1-H)}) \leq 8\ln(2)(1-H) \\
    \text{and}\quad  4(1-2^{H-1}) &= 4(1-e^{-\ln(2)(1-H)}) \leq 4\ln(2)(1-H).
\end{align*}
Summarizing the above estimates, we obtain
\begin{align*}
    \|g_n^H\|_{\mathscr H_n^H}^2 &\leq \frac{1}{(\kappa_n^H)^2}\left( 8d\ln(2)(1-H) + 4d(d-1)\ln(2)(1-H)\right) = \frac{4d(d+1)\ln(2)(1-H)}{(\kappa_n^H)^2}.
\end{align*}
Using $\kappa_n^H \geq d(1-H)$ gives us
\begin{align}
    \|g_n^H\|_{\mathscr H_n^H}^2 \leq \frac{4d(d+1)\ln(2)}{d^2(1-H)} =:\frac{C}{1-H}.
\end{align}
This bound is a crucial uniform estimate in the change-of-measure argument.
Using $g_n^H(k)\geq1$ for all $k\in\Tilde{T}_n$ in the second step and Proposition~3 in \cite{Au18} in the third step, we can thus conclude that
    \begin{align}
        \p\left(\max_{k\in T_{n}}B_{k}^H \leq 0\right)  \notag
        &= \p(\forall k \in \Tilde{T}_{n}: B_k^H + g_{n}^H(k) \leq 0 + g_{n}^H(k))\notag\\
        &\geq \p(\forall k \in \Tilde{T}_{n}: B_k^H + g_{n}^H(k) \leq 1) \notag\\
        &\geq \p\left(\max_{k\in \Tilde{T}_n}B_{k}^H \leq 1\right)  \cdot\exp\left(-\sqrt{2\|g_{n}^H\|^2_{\mathscr{H}_{n}^H}\ln(1/p_{n}^H)}-\|g_{n}^H\|_{\mathscr{H}_{n}^H}^2/2\right) \notag\\
        &\geq \p\left(\max_{k\in T_{n}}B_{k}^H \leq 1\right) \cdot\exp\left(-\sqrt{\frac{2C\ln(1/p_{n}^H)}{1-H}}-\frac{C}{2(1-H)}\right). \notag
    \end{align}
Reordering the last inequality and applying Lemma~\ref{Lem:First_Upper_Bound} gives us the claim.
\end{proof}

To complete the proof of the upper bound in the parameter regime $\mathcal A$, we need
lower bounds for the probabilities appearing
in the change-of-measure arguments above. Here, we distinguish the regimes $\mathcal A_1$, $\mathcal A_2$ and $\mathcal A_3$.

\begin{Proposition}
\label{prop:discrete-lower-bounds}
Let $0<H_1<1/2<H_2<1$ be fixed constants, let $f$ be as in \eqref{def:f},
and let $p_n^H$ be as in Lemma~\ref{prop:change-of-measure}.
Then there exist
positive constants $c_0,c_1,c_2,c_3$ and
$n_0\in\N$ such that, for all $n\geq n_0$,
the following estimates hold uniformly in $H$
within the respective ranges:
\[
\begin{array}{c|c|l}
    \text{Case} & \text{Range of }H
    & \text{Lower bound for }p_n^H\\
    \hline
    \mathcal A_1 & 0<H<f(n)
      & p_n^H\geq
        c_0\exp\left(-c_1(\ln(n))^{1+\delta}\right)
        \\[2mm]
    \mathcal A_2 & f(n)\leq H<H_1
      & p_n^H\geq c_2n^{-4d}
        \\[2mm]
    \mathcal A_3 & H_1\leq H\leq H_2
      & p_n^H\geq c_3n^{-2d}.
\end{array}
\]
\end{Proposition}
\begin{Remark}
The estimate in Case $\mathcal A_3$ follows directly from Theorem~\ref{Thm:Main}(a). The exponent $2d$ here and $4d$ in Case $\mathcal A_2$ are not optimal, but any polynomial lower bound suffices, since in the proof of Theorem~\ref{Thm:Main}(b) in Case $\mathcal A$, we only need that $\ln(1/p_n^H)=o((\ln(n))^2)$ uniformly in $H$. The proofs of Cases $\mathcal A_1$ and $\mathcal A_2$ are given in Section~\ref{sec:3}.
\end{Remark}

\begin{proof}[Proof of (b) in Theorem~\ref{Thm:Main}, Case $\mathcal A$]
Let $(T,H)\in \mathcal A$, i.e.\ $0<H\leq H_2$, and set $n:=\lfloor T\rfloor$.
Throughout the proof, all constants are independent of $H$ and $T$.
We combine the change-of-measure estimate from
Lemma~\ref{prop:change-of-measure} with the lower bounds from
Proposition~\ref{prop:discrete-lower-bounds}. First, we estimate
\begin{align*}
    \p\left( \max_{t\in [-T,T]^d}B_t^H \leq 1\right) \leq \p\left(\max_{k \in T_n}B_k^H \leq 1\right).
\end{align*}
By Lemma~\ref{prop:change-of-measure},
\begin{align*}
    p_n^H
    \leq n^{-d}
    \exp\left(
        \sqrt{\frac{2c_0\ln(1/p_n^H)}{1-H}}
        +\frac{c_0}{2(1-H)}
    \right),
\end{align*}
where $c_0>0$ depends only on $d$.
We will show that the exponent on the r.h.s. of the
above inequality is $o(\ln(n))$, uniformly in
$H\in(0,H_2]$.
To this end, note that $1-H\geq 1-H_2=:c_1>0$, hence
\begin{align}
    p_n^H
    &\leq n^{-d}
    \exp\left(
        \sqrt{\frac{2c_0\ln(1/p_n^H)}{c_1}}
        +\frac{c_0}{2c_1}
    \right).
    \label{eq:upper-bound-completion}
\end{align}
Here, $c_1>0$ depends only on $H_2$ and is, in particular,
independent of $H$ and $n$.
We now use the lower bounds from
Proposition~\ref{prop:discrete-lower-bounds}
to estimate $\ln(1/p_n^H)$ in each of the three regimes.
By Proposition~\ref{prop:discrete-lower-bounds}, we have, for all sufficiently large $n$ and uniformly in $H\in(0,H_2]$,
\begin{align*}
    p_n^H
    \geq\min\left\{c_2\exp\left(-c_3(\ln(n))^{1+\delta}\right),\,c_4n^{-4d},\,c_5n^{-2d}\right\}
    =c_2\exp\left(-c_3(\ln(n))^{1+\delta}\right),
\end{align*}
where the last equality holds for all sufficiently large $n$, since $(\ln(n))^{1+\delta}/\ln(n)\to\infty$. Consequently,
\begin{align*}
    \sup_{H\in(0,H_2]}\ln(1/p_n^H)
    \leq c_3(\ln(n))^{1+\delta}-\ln(c_2)=o((\ln(n))^2),
\end{align*}
since $\delta<1$. Inserting this estimate into \eqref{eq:upper-bound-completion}
and using $n\sim T$ proves Theorem~\ref{Thm:Main}(b) in Case~$\mathcal A$.
\end{proof}

\subsection{The Case \texorpdfstring{$\mathcal B$}{B}}

The change-of-measure estimate from Lemma \ref{prop:change-of-measure} contains a factor of $(1-H)^{-1}$ in the exponent, which diverges as $H\rightarrow1$. To avoid this difficulty, we consider a smaller barrier of height $\sqrt{1-H}$ instead of $1$ in the region $\mathcal B$. This allows us to rescale the RKHS shift constructed above and obtain a uniformly bounded squared RKHS norm. The resulting estimate will later be applied to a stretched lattice using the self-similarity of FBF.

\begin{Lemma}
\label{lem:change-of-measure-close-1}
Let $H\in(0,1)$ and $n\in\N$.
Define
\[
    p_{n,\sqrt{1-H}}^H
    :=
    \P\left(
        \max_{k\in T_n}B_k^H\leq\sqrt{1-H}
    \right).
\]
Then there exists a constant $C>0$, depending
only on $d$, such that
\begin{align}
     p_{n,\sqrt{1-H}}^H
    \leq
    \P\left(
        \max_{k\in T_n}B_k^H\leq0
    \right)
    \exp\left(
        \sqrt{2C\ln(1/p_{n,\sqrt{1-H}}^H)}
        +\frac C2
    \right).  \label{eq:mod_change}
\end{align}
\end{Lemma}

\begin{proof}
We proceed as in the proof of
Lemma~\ref{prop:change-of-measure}.
Recall that the function $g_n^H \in \mathscr H_{n}^H$ constructed
there satisfies
\[
    g_n^H(k)\geq1,
    \qquad
    \|g_n^H\|_{\mathscr H_n^H}^2
    \leq\frac{C}{1-H},
\]
for some constant $C > 0$ and all $k \in \tilde T_n$. We set $\widehat g_n^H:= \sqrt{1-H}g_n^H$. Then
\begin{align*}
         \widehat g_n^H(k)\geq \sqrt{1-H}, \qquad \|\widehat g_n^H\|_{\mathscr H_n^H}^2
    &=(1-H)\|g_n^H\|_{\mathscr H_n^H}^2\leq C,
\end{align*}
for all $k \in \Tilde{T}_n$.
Applying the same change-of-measure
argument as in Lemma~\ref{prop:change-of-measure}
with the scaled function $\widehat g_n^H$
yields \eqref{eq:mod_change}.
\end{proof}

Although the modified change-of-measure estimate no longer contains the diverging factor $(1-H)^{-1}$ in the exponent, the smaller barrier requires us to work on a stretched lattice when estimating the persistence probability at barrier $1$. As a consequence, the number of lattice points decreases, and the discrete upper bound from Lemma~\ref{Lem:First_Upper_Bound} is no longer sufficient to obtain the desired decay rate.

We therefore refine the discrete upper bound at barrier zero. Instead of summing over all possible locations of the maximum, as in Lemma~\ref{Lem:First_Upper_Bound}, we restrict the sum to points in the interior third of the cube. This leads to the following estimate.

\begin{Lemma}[Refined discrete upper bound at barrier zero]
\label{Lem:First_Upper_Bound_H_close_1}
For $n\in\N$, let
\begin{align}
    G_n:=[0,1]^d\cap\frac{1}{n}\Z^d
    \qquad\text{and}\qquad
    I_n:=\left(\frac13,\frac23\right)^d\cap\frac{1}{n}\Z^d. \label{eq:G_I}
\end{align}
There exist a constant $C>0$ and
$n_0\in\N$ such that for all $H\in(0,1)$ and $n\geq n_0$,
\begin{align*}
    \p\left(
        \max_{k\in T_n}B_k^H\leq 0
    \right)
    \leq C n^{-d}\p\left(
        \tau_{G_n}^H\in I_n
    \right).
\end{align*}
\end{Lemma}

\begin{proof}
We proceed as in the proof of Lemma~\ref{Lem:First_Upper_Bound},
following the argument of \cite{Au18}.
However, instead of summing over all points in
$\{1,\ldots,n\}^d$, we restrict the sum to the
interior of the cube. 

First we note that for sufficiently large $n$, we have $|nI_n| \geq c_0 n^d$
for some constant $c_0>0$ depending only on $d$.
Using the same arguments as in
Lemma~\ref{Lem:First_Upper_Bound}, we obtain
\begin{align*}
    |nI_n|\cdot \p&\left(\max_{k\in T_n}B_k^H\leq 0\right)\\
    &= \sum_{l=(l_1,...,l_d)\in nI_n}
    \p\left(B_{(k_1,\ldots,k_d)}^H\leq 0:
    k_i=-n,\ldots,n
    \text{ for }i=1,\ldots,d\right)\\
    &\leq \sum_{l\in nI_n}
    \p\left(B_{(k_1,\ldots,k_d)}^H\leq 0:
    k_i=-l_i,\ldots,n-l_i
    \text{ for }i=1,\ldots,d\right)\\
    &= \sum_{l\in nI_n}
    \p\left(B_{(k_1,\ldots,k_d)}^H
    \leq B_{(l_1,\ldots,l_d)}^H:
    k_i=0,\ldots,n \text{ for }i=1,\ldots,d\right)\\
    &= \sum_{l\in nI_n}
    \p\left(\tau_{[0,n]^d\cap\Z^d}^H
    =(l_1,\ldots,l_d)\right)\\
    &= \p\left(\tau_{[0,n]^d\cap\Z^d}^H
    \in nI_n\right)\\
    &= \p\left(\tau_{G_n}^H
    \in I_n\right).
\end{align*}
Here, we used the stationary increments of
the FBF in the third step, the disjointness of the events $\{\tau^H_{[0,n]^d\cap\Z^d}=(l_1,\ldots,l_d)\}$ in the fifth step, and
self-similarity in the last equality. Dividing by $|nI_n|\geq c_0n^d$ yields the claim with $C:=1/c_0$.
\end{proof}

For the parameter region $\mathcal B$,
we first investigate the location of the
maximum as $H\uparrow1$.
The following result provides both the upper
bound needed to refine the discrete persistence
estimate at barrier zero and a lower bound
that will later be used to estimate the occurring
probability $p_{n,\sqrt{1-H}}^H$ 
in the modified change-of-measure argument.

\begin{Lemma}
\label{lem:interior-maximizers}
There exist constants $H_2<1$, $c,C>0$
and $n_0\in\N$ such that, for every
$H\in(H_2,1)$,
\begin{align}
       \P\left(\tau_{[0,1]^d}^H\in (1/3,2/3)^d\right)
    \geq c(1-H)^{d/2}, \label{Int_lower_bd}
\end{align}
and, for all $n\geq n_0$, with $G_n$ and $I_n$ as in \eqref{eq:G_I},
\begin{align}
        \P\left(\tau_{G_n}^H\in I_n\right)
    \leq C(1-H)^{d/2}. \label{Int_upper_bd}
\end{align}
\end{Lemma}

Letting $n\to\infty$ in \eqref{Int_upper_bd}, we also obtain an upper bound
for the continuous maximizer of the same order $(1-H)^{d/2}$ as the lower
bound in \eqref{Int_lower_bd}. Indeed, by continuity of the sample paths and uniqueness of
$\tau_{[0,1]^d}^H$, we have $\tau_{G_n}^H\to\tau_{[0,1]^d}^H$ almost surely,
so Fatou's lemma yields
\begin{align*}
    c(1-H)^{d/2}
    \leq\P\left(\tau_{[0,1]^d}^H\in(1/3,2/3)^d\right)
    \leq\liminf_{n\to\infty}\P\left(\tau_{G_n}^H\in I_n\right)
    \leq C(1-H)^{d/2}
\end{align*}
for all $H\in(H_2,1)$.

The proof of Lemma~\ref{lem:interior-maximizers}
is given in Section~\ref{sec:3}.
It relies on a decomposition of the FBF
into a finite-dimensional Gaussian component
capturing its limiting linear behavior as $H\uparrow1$,
and an independent remainder which, after
rescaling by $(1-H)^{-1/2}$, converges to
a nontrivial Gaussian process.

To prepare the proof of
Theorem~\ref{Thm:Main}(b) in Case $\mathcal B$,
we aim to apply the modified change-of-measure
estimate from
Lemma~\ref{lem:change-of-measure-close-1}.
Since this estimate involves the smaller barrier
$\sqrt{1-H}$, we need to relate it to the
persistence probability at barrier $1$.
To this end, we consider a stretched lattice
whose spacing depends on $H$. For $T>0$ and $g$ as in \eqref{def:g}, choose
\begin{align}
        N:=\left\lfloor\frac{T}{g(H)}\right\rfloor, \label{def:N}
\end{align}
so that $g(H)T_N\subseteq[-T,T]^d$.
By self-similarity of the FBF and
$g(H)^H=(1-H)^{-1/2}$, we obtain
\begin{align}
    \P\left(
        \sup_{t\in[-T,T]^d}B_t^H\leq1
    \right)
    &\leq
    \P\left(
        \max_{k\in T_N}B_{g(H)k}^H\leq1
    \right)=
    \P\left(
        \max_{k\in T_N}B_k^H
        \leq\sqrt{1-H}
    \right)=:p_{N,\sqrt{1-H}}^H, \label{eq:upper_bd_N&def:pn1-H}
\end{align}
where we used the notation introduced in
Lemma~\ref{lem:change-of-measure-close-1}.
To apply this lemma with $n=N$, we still need
a suitable lower bound for
$p_{N,\sqrt{1-H}}^H$ to control the logarithmic
term appearing in the exponent of the
upper bound.
This is the purpose of the following lemma.

\begin{Lemma}
\label{lem:discrete-lower-bound-B}
Let $H_2$ and $n_0$ be as at the beginning of this section, and let $N$ and $p_{N,\sqrt{1-H}}^H$ be
as in \eqref{def:N} and \eqref{eq:upper_bd_N&def:pn1-H}. Then there exist constants $C>0$ and $T_0>0$ such
that, for all $T\geq T_0$ and $H\in(H_2,1)$ satisfying
$g(H)\leq T/n_0$, we have
\[
    p_{N,\sqrt{1-H}}^H
    \geq CT^{-5d}.
\]
\end{Lemma}

\begin{proof}[Proof of Lemma~\ref{lem:discrete-lower-bound-B}]
We combine the lower bound from
Lemma~\ref{lem:interior-maximizers}
with the estimate from
Lemma~\ref{Lem:Helpful_Lower_Bd}.
We set $m:=\lceil T^3\rceil$.
Since $1 \leq g(H)\leq T/n_0$, the definition of $N$ in \eqref{def:N} yields $N\geq n_0$.
Moreover,
\begin{align}
    1-H
    =g(H)^{-2H}
    \geq\left(\frac{n_0}{T}\right)^{2H}\geq \left(\frac{n_0}{T}\right)^{2}.
    \label{eq:case-B-epsilon}
\end{align}

We now apply Lemma~\ref{Lem:Helpful_Lower_Bd}
with $n=N$ and $a=\sqrt{1-H}$ to obtain
\begin{align}
    (Nm+1)^d
    \P&\left(
        \max_{k\in T_N}B_k^H
        \leq\sqrt{1-H}
    \right)
    \notag\\
    &\geq (Nm+1)^d
    \P\left(
        \max_{t\in\Omega_{N,m}}B_t^H
        \leq\sqrt{1-H}
    \right) \notag
    \\
    &\geq
    \P\left(
        \tau_{[0,1]^d}^H\in(1/3,2/3)^d
    \right)
    -
    \P\left(
        e_{Nm}^H>\sqrt{1-H}N^{-H}
    \right).
    \label{eq:case-B-lower-combination}
\end{align}
In the first inequality, we used that $T_N\subseteq\Omega_{N,m}$ with $\Omega_{N,m}$ as in \eqref{eq:Def_Omega}.
    
We next control the discretization error.
Since $N\leq T$, $m=\lceil T^3\rceil$ and $H\geq H_2$, we have $Nm\leq2T^4\leq(2T)^4$ for $T\geq 1$, and hence
\begin{align*}
          c_0m^{-H}\sqrt{\ln(Nm)+\frac1H}
     &\leq c_0 T^{-3H}\sqrt{4\ln(2T)+\frac{1}{H_2}}\\
     &\leq \sqrt{1-H}\,c_0 T^{-2H_2}\sqrt{4\ln(2T)+\frac{1}{H_2}}\\
     &\leq \frac{\sqrt{1-H}}{2},
\end{align*}
where $c_0>0$ is the constant from
Lemma~\ref{Lem:Exp_Discretisation_Error}.
In the second inequality, we used
$T^{-H}\leq(T/n_0)^{-H}\leq\sqrt{1-H}$,
which follows from $n_0\geq1$ and \eqref{eq:case-B-epsilon}.
The last inequality holds for all sufficiently large $T$,
uniformly in $H$.
Hence, for all sufficiently large $T$,
the condition of Lemma~\ref{Lem:Discretisation_Error}
is satisfied uniformly for all $H\in(H_2,1)$ satisfying
$g(H)\leq T/n_0$.
Consequently,
\begin{align*}
    \P\left(
        e_{Nm}^H>\sqrt{1-H}N^{-H}
    \right)
    &\leq
    \exp\left(
        -\frac{(1-H) m^{2H}}{8d^H}
    \right)\leq
    \exp\left(-c_1T^{4H_2}\right),
\end{align*}
where $c_1>0$ is a constant independent of $H$ and $T$.
The second inequality follows from
\eqref{eq:case-B-epsilon} and our choice of $m$. \\
Let $c_2>0$ denote the constant in the lower bound
\eqref{Int_lower_bd} from
Lemma~\ref{lem:interior-maximizers}.
For all sufficiently large $T$, we have
$\exp(-c_1T^{4H_2})=o(T^{-d})$ and hence
\begin{align}
    \P\left(
        e_{Nm}^H>\sqrt{1-H}N^{-H}
    \right)
    &\leq \exp\left(-c_1T^{4H_2}\right) \leq \frac{c_2}{2}
    \left(\frac{T}{n_0}\right)^{-d}  \leq \frac{c_2}{2}(1-H)^{d/2},
    \label{eq:second_part}
\end{align}
where the last inequality follows from \eqref{eq:case-B-epsilon} raised to the power $d/2$.
Combining \eqref{eq:second_part} and \eqref{Int_lower_bd}
with \eqref{eq:case-B-lower-combination}, we obtain
\begin{align*}
    (Nm+1)^d
    \P\left(
        \max_{k\in T_N}B_k^H
        \leq\sqrt{1-H}
    \right)
    \geq\frac{c_2}{2}(1-H)^{d/2}.
\end{align*}

Finally, since $N\leq T$ and $m=\lceil T^3\rceil$,
we have $Nm+1\leq 2T^4$ for all sufficiently large $T$.
Using \eqref{eq:case-B-epsilon} raised to the power $d/2$ once more and $n_0\geq1$, we obtain
\begin{align*}
    \P\left(
        \max_{k\in T_N}B_k^H
        \leq\sqrt{1-H}
    \right)\geq
    \frac{c_2(1-H)^{d/2}}
         {2(Nm+1)^d}\geq c_3T^{-d}T^{-4d}
    =c_3T^{-5d},
\end{align*}
where $c_3>0$ is a constant independent of $H$ and $T$.
This proves the claim with $C:=c_3$.
\end{proof}

We are now finally ready to prove Theorem~\ref{Thm:Main} in the Case $\mathcal B$.

\begin{proof}[Proof of (b) in Theorem~\ref{Thm:Main}, Case $\mathcal B$]
Let $(T,H)\in \mathcal B$, i.e.\ $H\in(H_2,1)$ and
$g(H)\leq T/n_0$.
Throughout the proof, all constants are independent
of $H$ and $T$. Recall from \eqref{def:N} and \eqref{eq:upper_bd_N&def:pn1-H} the definitions of $N$ and $p_{N,\sqrt{1-H}}^H$, as well as the estimate
\begin{align*}
    \P\left(
        \max_{t\in[-T,T]^d}B_t^H\leq1
    \right)
    \leq p_{N,\sqrt{1-H}}^H.
\end{align*}
By the modified change-of-measure estimate
from Lemma~\ref{lem:change-of-measure-close-1},
\begin{align}
    p_{N,\sqrt{1-H}}^H
    &\leq
    \P\left(
        \max_{k\in T_N}B_k^H\leq0
    \right)\cdot
    \exp\left(
        \sqrt{
            2c_0\ln(1/p_{N,\sqrt{1-H}}^H)
        }
        +\frac{c_0}{2}
    \right).
    \label{eq:upper-bound-B-change}
\end{align}
By our choice of $H_2$ and $n_0$, and since $N\geq n_0$,
we may apply
Lemma~\ref{Lem:First_Upper_Bound_H_close_1}
and Lemma~\ref{lem:interior-maximizers}.
This yields
\begin{align*}
    \P\left(
        \max_{k\in T_N}B_k^H\leq0
    \right)
    &\leq c_1N^{-d}
    \P\left(
        \tau_{G_N}^H\in I_N
    \right)\\
    &\leq c_2N^{-d}(1-H)^{d/2}\\
    &\leq c_2 2^dT^{-d}g(H)^d(1-H)^{d/2}\\
    &= c_2 2^dT^{-d}(1-H)^{-\frac{d(1-H)}{2H}},
\end{align*}
where the third inequality follows from
$N\geq T/(2g(H))$, which holds since
$T/g(H)\geq n_0\geq1$.
Since $H\geq H_2>0$ and
$x\ln(1/x)\leq1/e$ for $x\in(0,1)$,
we obtain
\begin{align*}
    (1-H)^{-\frac{d(1-H)}{2H}}
    \leq \exp\left(\frac{d}{2eH_2}\right),
\end{align*}
which implies that, for some constant $c_3 > 0$,
\begin{align}
    \P\left(
        \max_{k\in T_N}B_k^H\leq0
    \right)
    \leq c_3T^{-d}.
    \label{eq:upper_bd_barrier_0}
\end{align}
Next, we estimate the term in the exponential in
\eqref{eq:upper-bound-B-change}.
By Lemma~\ref{lem:discrete-lower-bound-B}, for all sufficiently large $T$,
$p_{N,\sqrt{1-H}}^H\geq c_4T^{-5d}$.
Consequently,
\begin{align*}
    \ln\bigl(1/p_{N,\sqrt{1-H}}^H\bigr)
    \leq 5d\ln(T)-\ln(c_4)
    = o\bigl((\ln(T))^2\bigr).
\end{align*}
Inserting this estimate into \eqref{eq:upper-bound-B-change}, we see that the term in the exponential is $o(\ln(T))$.
Combining this with
\eqref{eq:upper_bd_barrier_0} and
\eqref{eq:upper-bound-B-change} proves Theorem~\ref{Thm:Main}(b) in Case~$\mathcal B$.
\end{proof}

\subsection{The Case \texorpdfstring{$\mathcal C$}{C}}

In this case, we obtain the desired upper bound directly
by considering the finite-dimensional distributions of
FBF at the points $\pm Te_i$, $i=1,\ldots,d$.
The idea is to exploit their limiting Gaussian structure
as $H\uparrow1$, which allows us to estimate the
persistence probability.

\begin{proof}[Proof of (b) in Theorem~\ref{Thm:Main}, Case $\mathcal C$]
Let $(T,H)\in \mathcal C$, i.e.\ $H\in(H_2,1)$ and
$g(H)>T/n_0$.
Throughout the proof, all constants are independent
of $H$ and $T$. \\
By restricting the maximum to the points
$\pm Te_i$, $i=1,\ldots,d$, and using
self-similarity of the FBF, we obtain
\begin{align}
    \P\left(
        \sup_{t\in[-T,T]^d}B_t^H\leq1
    \right)
    &\leq
    \P\left(
        B_{\pm Te_i}^H\leq1,
        \ i=1,\ldots,d
    \right)\notag\\
    &=
    \P\left(
        B_{\pm e_i}^H\leq T^{-H},
        \ i=1,\ldots,d
    \right).
    \label{eq:self-sim_argument}
\end{align}
We proceed to estimate the latter probability.
To this end, we decompose the Gaussian vector
of values at the points $\pm e_i$ into a component
that captures the limiting behavior as $H\uparrow1$
and a remainder whose variance tends to zero.
For $i=1,\ldots,d$, define
\begin{align*}
    S_i^H:=\frac{B_{e_i}^H-B_{-e_i}^H}{2},
    \qquad
    D_i^H:=\frac{B_{e_i}^H+B_{-e_i}^H}{2}.
\end{align*}
Then $B_{\pm e_i}^H=D_i^H\pm S_i^H$.
By the symmetry of the covariance kernel,
\begin{align*}
    \operatorname{Cov}(S_i^H,D_j^H)
    =\frac14\left(
        K^H(e_i,e_j)+K^H(e_i,-e_j)
        -K^H(-e_i,e_j)-K^H(-e_i,-e_j)
    \right)=0
\end{align*}
for all $i,j=1,\ldots,d$.
Since $S^H$ and $D^H$ are jointly Gaussian,
they are independent. 

This decomposition allows us to estimate the
persistence probability by conditioning on $D^H$.
Indeed, since $B_{\pm e_i}^H=D_i^H\pm S_i^H$,
the conditions $B_{e_i}^H\leq T^{-H}$ and
$B_{-e_i}^H\leq T^{-H}$ imply
\begin{align*}
    S_i^H\leq T^{-H}-D_i^H,
    \qquad
    -S_i^H\leq T^{-H}-D_i^H.
\end{align*}
Consequently,
\begin{align*}
    |S_i^H|
    \leq T^{-H}-D_i^H
    \leq T^{-H}+|D_i^H|.
\end{align*}
It follows that
\begin{align}
    \P\left(
        B_{\pm e_i}^H\leq T^{-H},\ i=1,\ldots,d
    \right)
    &\leq \p(\|S^H\|_\infty
        \leq T^{-H}+\|D^H\|_\infty)\notag\\
    &= \E_{D^H}\left[\p_{S^H}\left(
        \|S^H\|_\infty
        \leq T^{-H}+\|D^H\|_\infty
    \right)\right],
    \label{eq:case-C-conditioning}
\end{align}
where we used the independence of $D^H$ and $S^H$
in the last step.
To estimate the probability inside the expectation,
we first note that
\begin{align*}
    \Cov(S_i^H,S_j^H)=0 \quad \text{for } i\neq j,
    \qquad \V[S_i^H]=2^{2H-2}.
\end{align*}
Consequently, the covariance matrix of $S^H$
is given by $2^{2H-2}\Id_d$.
Since $2^{2H-2}\geq 1/4$ for all $H\in(0,1)$,
the density of $S^H$ is bounded by some constant $c_1>0$ uniformly in $H\in(0,1)$.
Thus, for every $r\geq 0$,
\begin{align*}
    \p\left(\|S^H\|_\infty\leq r\right)
    \leq \int_{[-r,r]^d} c_1 \,dx
    = c_1(2r)^d
    = c_2r^d,
\end{align*}
where $c_2 := 2^d c_1$.
Using this, we obtain
\begin{align}
    \E_{D^H}\left[\p_{S^H}\left(
        \|S^H\|_\infty
        \leq T^{-H}+\|D^H\|_\infty
    \right)\right]
    &\leq
    \E\left[c_2\left(
        T^{-H}+\|D^H\|_\infty
    \right)^d\right]\notag\\
    &\leq c_2 2^{d-1}\left(
        T^{-Hd}+\E\left[\|D^H\|_\infty^d\right]
    \right),
    \label{eq:case-C-expectation}
\end{align}
where the last inequality follows from
$(x+y)^d\leq 2^{d-1}(x^d+y^d)$
for any $x,y\in\R_{\geq 0}$.
It therefore remains to control the $d$-th moment of $D^H$.
For $i=1,\ldots,d$, we have
\begin{align*}
    \V[D_i^H]
    &=1-2^{2H-2}\leq 2\ln(2)(1-H),
\end{align*}
where we used $1-e^{-x}\leq x$ for $x\geq0$.
Since $D_1^H$ is a centered Gaussian random variable, we have $D_1^H\overset{d}{=}\V[D_1^H]^{1/2}\zeta$ with $\zeta\sim\mathcal N(0,1)$. Using that the $D_i^H$ are identically distributed and the variance bound above, we obtain
\begin{align}
    \E[\|D^H\|_\infty^d]
    \leq \E\Big[\sum_{i=1}^d|D_i^H|^d\Big]
    = d\,\E[|D_1^H|^d]
    = d\,\V[D_1^H]^{d/2}\,\E[|\zeta|^d]
    \leq c_3(1-H)^{d/2},
    \label{eq:Upper_Bd_moment_d}
\end{align}
for some constant $c_3>0$.
Since $g(H)>T/n_0$, we have $1-H < (n_0/T)^{2H}$.
As $H\in(H_2,1)$, this implies
$(1-H)^{d/2}\leq n_0^dT^{-Hd}$
and $1-H\leq c_4T^{-2H_2}$ for some constant $c_4>0$
and all sufficiently large $T$.
In particular, $1-H=o(1)$ uniformly throughout
the parameter region $\mathcal C$.\\
Combining these estimates with \eqref{eq:self-sim_argument},
\eqref{eq:case-C-conditioning},
\eqref{eq:case-C-expectation} and \eqref{eq:Upper_Bd_moment_d}, we obtain
\begin{align*}
    \sup_{H:\,(T,H)\in \mathcal C}\P\left(
        \sup_{t\in[-T,T]^d}B_t^H\leq1
    \right)
    &\leq
    \sup_{H:\,(T,H)\in \mathcal C}
    c_5\left(T^{-Hd}+(1-H)^{d/2}\right)\\
    &\leq \sup_{H:\,(T,H)\in \mathcal C}c_6T^{-Hd}\\
    &=\sup_{H:\,(T,H)\in \mathcal C}c_6T^{-d+(1-H)d}\\
    &=T^{-d+o(1)},
\end{align*}
for suitable constants $c_5,c_6>0$,
which completes Case $\mathcal C$.
\end{proof}

\section{\texorpdfstring{Proof of Corollaries~\ref{Cor:Main_Random_H} and~\ref{Cor:Main_Small_Level}}{Proof of Corollaries 1.2 and 1.3}}
\label{sec:proof-small-barrier}

Corollary~\ref{Cor:Main_Random_H} follows directly from
Theorem~\ref{Thm:Main}. Indeed, the upper bound is an immediate
consequence of Theorem~\ref{Thm:Main}(b), and for the lower bound,
we choose a compact interval $K\subset(0,1)$ with
$\P_{\mathcal H}(\mathcal H\in K)>0$ and use Theorem~\ref{Thm:Main}(a) to obtain
\begin{align*}
    \E_{\mathcal H}\left[
        \P_B\left(
            \max_{t\in[-T,T]^d}B_t^{\mathcal H}\leq1
        \right)
    \right]
    \geq
    \P_{\mathcal H}(\mathcal H\in K)
    \inf_{H\in K}
    \P_B\left(
        \max_{t\in[-T,T]^d}B_t^H\leq1
    \right)
    \geq T^{-d+o(1)}.
\end{align*}
In the remainder of this section, we show how
Corollary~\ref{Cor:Main_Small_Level} follows from the uniform
persistence estimates in Theorem~\ref{Thm:Main}.

\begin{proof}[Proof of Corollary~\ref{Cor:Main_Small_Level}]
Let $\varepsilon\in(0,1)$. By self-similarity and since
$\mathcal H\leq H_0$ almost surely,
Theorem~\ref{Thm:Main}(b) yields
\begin{align*}
    \E_{\mathcal H}\left[
        \P_B\left(
            \max_{t\in[-1,1]^d}B_t^{\mathcal{H}}\leq\varepsilon
        \right)
    \right]
    &=
    \E_{\mathcal H}\left[
        \P_B\left(
            \max_{t\in[-\varepsilon^{-1/\mathcal{H}},
                         \varepsilon^{-1/\mathcal{H}}]^d}
            B_t^\mathcal{H}\leq1
        \right)
    \right]\\
    &\leq
    \E_{\mathcal H}\left[
        \P_B\left(
            \max_{t\in[-\varepsilon^{-1/H_0},
                         \varepsilon^{-1/H_0}]^d}
            B_t^\mathcal{H}\leq1
        \right)
    \right]\\
    &\leq \varepsilon^{d/H_0+o(1)}.
\end{align*}

For the lower bound, fix any $\delta > 0$ such that $H_0 - \delta > 0$, and choose $\eta\in[0,\delta)$ such that $H_0-\eta<1$ and $\P_{\mathcal H}(\mathcal H\in[H_0-\delta,H_0-\eta])>0$. If $H_0<1$, we can take $\eta=0$, and if $H_0=1$, such an $\eta$ exists since $\mathcal H<1$ almost surely.
By self-similarity and
Theorem~\ref{Thm:Main}(a),
\begin{align*}
    &\E_{\mathcal H}\left[
        \P_B\left(
            \max_{t\in[-1,1]^d}
            B_t^{\mathcal H}\leq\varepsilon
        \right)
    \right]\\
    &\quad\geq
    \P_{\mathcal H}(\mathcal H\in[H_0 - \delta,H_0-\eta])
    \inf_{H\in[H_0 - \delta,H_0-\eta]}
    \P_B\left(
        \max_{t\in[-\varepsilon^{-1/H},
                     \varepsilon^{-1/H}]^d}
        B_t^H\leq1
    \right)\\
    &\quad\geq
    \P_{\mathcal H}(\mathcal H\in[H_0-\delta,H_0-\eta])
    \inf_{H\in[H_0-\delta,H_0-\eta]}
    \P_B\left(
        \max_{t\in[-\varepsilon^{-1/(H_0-\delta)},
                     \varepsilon^{-1/(H_0-\delta)}]^d}
        B_t^H\leq1
    \right)\\
    &\quad\geq
    \varepsilon^{d/(H_0-\delta)+o(1)}.
\end{align*}
Taking logarithms, dividing by
$\ln(\varepsilon)<0$, and letting first
$\varepsilon\downarrow0$ and then
$\delta \downarrow 0$ yields the claimed
lower bound.
\end{proof}

\section{Proof of the remaining results} \label{sec:3}

In this section, we prove Proposition~\ref{prop:discrete-lower-bounds} and
Lemma~\ref{lem:interior-maximizers}, as announced in
Section~\ref{sec_UB}. Throughout, we denote by $t_0$ the center
of $[0,1]^d$ and by $A$ the complement of its interior third, i.e.
\begin{align}
    t_0 := (1/2,\ldots,1/2),
    \qquad
    A := [0,1]^d\setminus(1/3,2/3)^d. \label{eq:def-t0-A}
\end{align}

\subsection{Proof of Proposition~\ref{prop:discrete-lower-bounds}}
In this section, we prove the lower bounds for
the discrete persistence probabilities stated in
Proposition~\ref{prop:discrete-lower-bounds}.
We consider the different regimes of the Hurst
parameter separately.

We begin with the case of very small Hurst
parameters. The proof is inspired by the proof of
Lemma~4.5 in \cite{AurzadaMueller2026} and
is based on a Gaussian comparison argument
using Slepian's lemma.

For this purpose, we will use the following
standard Gaussian tail estimates, known as
Mills' ratio inequalities, see e.g. $(10)$ in \cite{gordon1941_mills_ratio}.
 \ If $\Phi$ is the distribution function of a standard normal distribution and $\phi$ its density we have 
    \begin{align}\label{Eq:Mills_Ratio_Inequalities}
        \frac{1}{x+1/x}\,\phi(x) \leq \Phi(-x)\leq \frac{1}{x}\,\phi(x),\qquad \text{for all $x> 0$.}
    \end{align}

\begin{proof}[Proof of Proposition \ref{prop:discrete-lower-bounds}, Case $\mathcal A_1$]
    Let $H\in(0,1)$ satisfy $H<f(n)$, as required
    in Case $\mathcal A_1$.
    Since $f(n)\to0$ as $n\to\infty$, we have
    $H<f(n)\leq 1/4$ for all sufficiently large $n$.
    First of all, we note that
    \begin{align}
        p_n^H &= \mathbb{P}\!\left( \max_{k\in T_n} B_k^H \leq 1\right)
        \geq \mathbb{P}\!\left( \max_{k\in T_n} B_k^H \leq 0 \right)
        = \mathbb{P}\!\left( \max_{k\in \Tilde{T}_n} B_k^H \leq 0 \right), \label{eq:p_n_first}
    \end{align}
    since $B_0^H = 0$. 
    The goal of the remainder of the proof is to find a suitable
    lower bound for the last expression in \eqref{eq:p_n_first}.

    {\it Step 1: Reduction to a simpler process.}
    For $k\in\Tilde{T}_n$, we set $\widehat B_k^H:=\|k\|^{-H}B_k^H$, which is standard normal. Since $\|k\|>0$, the last probability in \eqref{eq:p_n_first} equals $\p(\max_{k\in\Tilde{T}_n}\widehat B_k^H\leq0)$.
    For $k,\ell\in\Tilde{T}_n$ with $k\neq\ell$ and $\|k\|\leq\|\ell\|$, using $\|\ell-k\|\leq\|k\|+\|\ell\|$, we obtain
    \begin{align*}
        \Cov(\widehat B_k^H,\widehat B_\ell^H)
        &=\frac{\|k\|^{2H}+\|\ell\|^{2H}-\|\ell-k\|^{2H}}{2\|k\|^H\|\ell\|^H}
        \\
        &\geq\frac12\left(\frac{\|\ell\|}{\|k\|}\right)^{-H}\left(1+\left(\frac{\|\ell\|}{\|k\|}\right)^{2H}-\left(1+\frac{\|\ell\|}{\|k\|}\right)^{2H}\right)
        \\
        &\geq\left(\frac{\|\ell\|}{\|k\|}\right)^{-H} \left(1-2^{2H-1}\right)\\
        &\geq\frac{(\ln(n))^{-\delta}}{4\sqrt d} =:\gamma_n.
    \end{align*}
        In the second inequality, we used that $\|\ell\|/\|k\|\geq1$ and that $x\mapsto1+x^{2H}-(1+x)^{2H}$ is monotone increasing for $x>0$, since $2H<1$. In the last inequality, we used $1-2^{2H-1}\geq1-2^{-1/2}\geq1/4$ and, since $\|\ell\|/\|k\|\leq\sqrt d n$,
    \begin{align*}
        \left(\frac{\|\ell\|}{\|k\|}\right)^{-H}\geq d^{-H/2}n^{-H}\geq d^{-1/2}(\ln(n))^{-\delta},
    \end{align*}
        where the last step follows from $H<f(n)$, which is equivalent to $n^H<(\ln(n))^{\delta}$.
    Now let $\zeta,(\zeta_k)_{k\in\Tilde{T}_n}$ be i.i.d.\ standard normal random variables and set
    \begin{align*}
        Y_k:=\sqrt{\gamma_n}\,\zeta+\sqrt{1-\gamma_n}\,\zeta_k,
        \qquad k\in\Tilde{T}_n.
    \end{align*}
    Then $\V[Y_k]=1=\V[\widehat B_k^H]$ and $\Cov(Y_k,Y_\ell)=\gamma_n\leq\Cov(\widehat B_k^H,\widehat B_\ell^H)$ for all $k\neq\ell$. Hence, Slepian's lemma yields
    \begin{align}
        \p\left(\max_{k\in\Tilde{T}_n}B_k^H\leq0\right)
        \geq\p\left(\max_{k\in\Tilde{T}_n}Y_k\leq0\right).
        \label{eq:slepian_Y}
    \end{align}

{\it Step 2: Lower bound for the comparison process.}
    Let $\mu_n:=\sqrt{2d\ln(n)}$. By the independence of $\zeta$ and $(\zeta_k)_{k\in\Tilde{T}_n}$, we have
    \begin{align}
        \p\left(\max_{k\in\Tilde{T}_n}Y_k\leq0\right)
        &\geq\p\left(\sqrt{\gamma_n}\,\zeta\leq-\sqrt{1-\gamma_n}\,\mu_n,\ \max_{k\in\Tilde{T}_n}\zeta_k\leq\mu_n\right)\notag\\
        &=\p\left(\zeta\leq-\mu_n\sqrt{\frac{1-\gamma_n}{\gamma_n}}\right)\cdot\p\left(\max_{k\in\Tilde{T}_n}\zeta_k\leq\mu_n\right).
        \label{eq:Y_split}
    \end{align}
  We first estimate the second factor in \eqref{eq:Y_split}. Since the $\zeta_k$ are i.i.d.\ and $|\Tilde{T}_n|\leq(3n)^d$, Bernoulli's inequality $(1-x)^m\geq1-mx$ for $x\in[0,1]$, $m\in\N$, and Mills' ratio inequalities (\ref{Eq:Mills_Ratio_Inequalities}) yield
\begin{align}
    \p\left(\max_{k\in\Tilde{T}_n}\zeta_k\leq\mu_n\right)
    =\left(1-\Phi(-\mu_n)\right)^{|\Tilde{T}_n|}
    \geq1-(3n)^d\,\frac{\phi(\mu_n)}{\mu_n}
    =1-\frac{3^d}{\sqrt{2\pi}\,\mu_n}
    \geq\frac12
    \label{eq:A1_second_factor}
\end{align}
for all sufficiently large $n$.

       For the first factor in \eqref{eq:Y_split}, we note that
    \begin{align*}
        \mu_n\sqrt{\frac{1-\gamma_n}{\gamma_n}}\leq\mu_n\gamma_n^{-1/2}=c_0(\ln(n))^{(1+\delta)/2}=:\nu_n,
        \qquad c_0:=2\sqrt2\,d^{3/4}.
    \end{align*}
    Since $\nu_n\geq1$ for all sufficiently large $n$, Mills' ratio inequalities (\ref{Eq:Mills_Ratio_Inequalities}) give
        \begin{align}
        \p\left(\zeta\leq-\mu_n\sqrt{\frac{1-\gamma_n}{\gamma_n}}\right)
        \geq\Phi(-\nu_n)
        \geq\frac{\phi(\nu_n)}{2\nu_n}
        =\frac{1}{2\sqrt{2\pi}\,\nu_n}e^{-\nu_n^2/2}
        \geq e^{-c_0^2(\ln(n))^{1+\delta}}
        \label{eq:A1_first_factor}
    \end{align}
    for all sufficiently large $n$.
      Combining \eqref{eq:p_n_first}, \eqref{eq:slepian_Y}, \eqref{eq:Y_split}, \eqref{eq:A1_second_factor} and \eqref{eq:A1_first_factor}, we arrive at
    \begin{align*}
        p_n^H\geq\frac12\exp\left(-c_0^2(\ln(n))^{1+\delta}\right)
    \end{align*}
    for all sufficiently large $n$, uniformly in $H<f(n)$. \qedhere
\end{proof}

We next consider small Hurst parameters bounded
below by $f(n)$, corresponding to regime $\mathcal A_2$.
As in the proof of Theorem~\ref{Thm:Main}(a) in Section~\ref{sec_LB},
we use Lemma~\ref{Lem:Helpful_Lower_Bd}
to obtain a lower bound for the discrete
persistence probability. The discretization
error can again be controlled by
Lemma~\ref{Lem:Discretisation_Error}.
Thus, it remains to establish a suitable
lower bound for the probability that the
maximum of FBF on $[0,1]^d$ is attained
in its interior third. This is the purpose
of the following lemma.

\begin{Lemma}\label{Lem:Case2}
    Let $f$ be as in \eqref{def:f} and let $0<H_1<1/2$.
    Then there exists $n_0\in\N$ such that, for all $n\geq n_0$,
    \begin{align*}
    \inf_{H\in[f(n),H_1]}\p\left(\tau_{[0,1]^d}^H\in(1/3,2/3)^d\right)
        \geq n^{-1}.
    \end{align*}
\end{Lemma}

    \begin{proof}
    Let $H\in(0,1)$ be such that $f(n)\leq H\leq H_1$.
    
        \textit{Step 1: Splitting $(B_t^H)_{t\in \R^d}$ into two independent processes.} 
         Recall $t_0$ and $A$ from \eqref{eq:def-t0-A}.
        First of all, we note that
       \begin{align}
    \p\left(\tau_{[0,1]^d}^H\in(1/3,2/3)^d\right)
    &=\p\left(
        \sup_{t\in(1/3,2/3)^d}B_t^H
        >\sup_{t\in A}B_t^H
    \right)\geq\p\left(
        B_{t_0}^H>\sup_{t\in A}B_t^H
    \right),\label{Eq:Step_1}
\end{align}
       i.e.\ we are left to show that for all sufficiently large $n$
\begin{align*}
    \inf_{f(n)\leq H\leq H_1}
    \p\left(B_{t_0}^H>\sup_{t\in A}B_t^H\right)
    \geq n^{-1}.
\end{align*}
The idea of the proof is to decompose
$(B_t^H)_{t\in\R^d}$ into two independent
components.
To do so, let us define for $t\in[0,1]^d$
\begin{align*}
    \alpha_H(t)&:=\frac{\Cov(B_t^H,B_{t_0}^H)}
    {\V(B_{t_0}^H)},\quad
    Z_t^H:=B_t^H-\alpha_H(t)B_{t_0}^H.
\end{align*}
By construction, we have
$B_t^H=\alpha_H(t)B_{t_0}^H+Z_t^H$
for all $t\in[0,1]^d$.
Moreover, $(Z_t^H)_{t\in[0,1]^d}$ and $B_{t_0}^H$ are indeed independent, since they are jointly Gaussian and for all $t\in[0,1]^d$
\begin{align*}
    \Cov(B_{t_0}^H,Z_t^H)
    &=\Cov(B_{t_0}^H,B_t^H)
    -\frac{\Cov(B_t^H,B_{t_0}^H)}{\V(B_{t_0}^H)}
    \Cov(B_{t_0}^H,B_{t_0}^H)
    =0.
\end{align*}

        \textit{Step 2: Estimation of $\alpha_H(t)$.}
        Using the covariance structure of the FBF and
the triangle inequality, we obtain
        \begin{align}
            \alpha_H(t) &= \frac{\|t\|^{2H}+\|t_0\|^{2H}-\|t-t_0\|^{2H}}{2\|t_0\|^{2H}} \notag\\
            &=  \frac{1}{2}+ \frac{\|t_0+t-t_0\|^{2H}-\|t-t_0\|^{2H}}{2\|t_0\|^{2H}} \notag\\
            &\leq \frac{1}{2}+\frac{(\|t_0\|+\|t-t_0\|)^{2H}-\|t-t_0\|^{2H}}{2\|t_0\|^{2H}} \notag\\
            &= \frac{1}{2}+ \frac{1}{2}\left(\left(1+\frac{\|t-t_0\|}{\|t_0\|} \right)^{2H}- \left( \frac{\|t-t_0\|}{\|t_0\|}\right)^{2H}\right). \notag
        \end{align}
      Since $\|t-t_0\| \geq  \|t-t_0\|_\infty \geq 1/6$ for $t\in A$ and $\|t_0\|= \frac{\sqrt{d}}{2}$ we have $\frac{\|t-t_0\|}{\|t_0\|} \geq \frac{1}{3\sqrt{d}}$. The function $x \mapsto (1+x)^{2H}-x^{2H}$ is monotone decreasing on $(0,\infty)$ for $H <  1/2$. Furthermore, for every $x\in(0,1]$, the function
$H\mapsto(1+x)^{2H}-x^{2H}$ is monotone increasing; we apply this with $x=\frac{1}{3\sqrt d}\leq1$. Therefore, for $t\in A$,
        \begin{align*}
            0 \leq \alpha_H(t) &\leq \frac{1}{2}+\frac{1}{2}\left( \left(1+\frac{1}{3\sqrt{d}}\right)^{2H_1}-\left(\frac{1}{3\sqrt{d}}\right)^{2H_1}\right) =: q,
        \end{align*}
       where the lower bound follows from
$\|t-t_0\|^{2H}\leq\|t\|^{2H}+\|t_0\|^{2H}$ by the subadditivity of $x\mapsto x^{2H}$ for $2H<1$.
       For any $b>0$, we have
        $(1+b)^{2H_1}<1^{2H_1}+b^{2H_1}$
        since $0 <H_1<1/2$, which implies that $q<1$.

        \textit{Step 3: Restriction to a ``nice'' set.}
        Let us for now assume that $\sup_{t\in A}Z_t^H < (1-q)\rho_H$ and that $B_{t_0}^H \geq \rho_H$ for some $\rho_H > 0$ that we will choose later depending on $H$. Then for any $t\in A$
        \begin{align*}
            B_t^H = \alpha_H(t)B_{t_0}^H + Z_t^H < qB_{t_0}^H + (1-q)\rho_H\leq  B_{t_0}^H,
        \end{align*}
        since $1-q > 0$. This yields
        \begin{align*}
            \left\{\sup_{t\in A}Z_t^H < (1-q)\rho_H\right\}\cap \left\{B_{t_0}^H \geq \rho_H \right\} \subseteq \left\{B_{t_0}^H > \sup_{t\in A}B_t^H \right\},
        \end{align*}
        and therefore by using the independence of $B_{t_0}^H$ and $(Z_t^H)_{t\in A}$ we have
        \begin{align}
            \p\left( B_{t_0}^H > \sup_{t\in A}B_t^H\right)\geq \p\left( \sup_{t\in A}Z_t^H < (1-q)\rho_H\right)\cdot \p \left( B_{t_0}^H \geq \rho_H \right).\label{Eq:Step_3}
        \end{align}

              \textit{Step 4: Estimation of $\p\left( \sup_{t\in A}Z_t^H < (1-q)\rho_H\right)$.}
Using $0\leq\alpha_H(t)\leq q$ for $t\in A$ from Step~2, $B_0^H=0$ and the definition of $e_1^H$ in \eqref{eq:modulus_of_continuity}, we obtain
\begin{align*}
    Z_t^H\leq|B_t^H|+\alpha_H(t)|B_{t_0}^H|
    \leq(1+q)\sup_{s\in[0,1]^d}|B_s^H|
    \leq(1+q)e_1^H,
    \qquad t\in A.
\end{align*}
By Lemma~\ref{Lem:Exp_Discretisation_Error} with $k=1$, we obtain
\begin{align*}
    \E\left[\sup_{t\in A} Z_t^H\right]
    \leq(1+q)\E\left[e_1^H\right]
    \leq\frac{c_0}{\sqrt H},
\end{align*}
for some constant $c_0\geq(1+q)C$, with $C$ from Lemma~\ref{Lem:Exp_Discretisation_Error}, that only depends on $d$ and $H_1$.
Let us set $\rho_H:=\frac{2c_0}{\sqrt{H}(1-q)}$.
Then by Markov's inequality, which is applicable
because of $\sup_{t\in A}Z_t^H\geq Z_0^H=0$, 
we have
\begin{align*}
    \p\left(\sup_{t\in A}Z_t^H \geq  (1-q)\rho_H \right) \leq \frac{\E[\sup_{t\in A}Z_t^H]}{(1-q)\rho_H} \leq \frac{\frac{c_0}{\sqrt{H}}}{(1-q)\frac{2c_0}{\sqrt{H}(1-q)}} = \frac{1}{2}.
\end{align*}
This implies
\begin{align}
    \p\left(\sup_{t\in A}Z_t^H <  (1-q)\rho_H \right) = 1 - \p\left(\sup_{t\in A}Z_t^H \geq  (1-q)\rho_H \right) \geq \frac{1}{2}.\label{Eq:Step_4}
\end{align}

                      \textit{Step 5: Estimation of $\p\left(B_{t_0}^H\geq \rho_H\right)$.}
Increasing $c_0$ if necessary, we may assume that $\rho_H/\|t_0\|^H\geq1$. Then Mills' ratio inequalities (\ref{Eq:Mills_Ratio_Inequalities}), together with $\frac{1}{x+1/x}\geq\frac{1}{2x}$ for $x\geq1$, yield
\begin{align*}
    \p\left(B_{t_0}^H\geq \rho_H\right)
    &=\Phi\left(-\frac{\rho_H}{\|t_0\|^H}\right)
    \geq\frac{\|t_0\|^H}{2\rho_H}
    \cdot\frac{1}{\sqrt{2\pi}}
    \exp\left(-\frac{\rho_H^2}{2\|t_0\|^{2H}}\right).
\end{align*}
Inserting $\rho_H=\frac{2c_0}{\sqrt{H}(1-q)}$
and using that $\|t_0\|^H=(\sqrt{d}/2)^H
\geq(1/2)^H\geq1/2$
gives us
\begin{align}
    \p\left(B_{t_0}^H\geq \rho_H\right)
    &\geq\frac{\sqrt{H}(1-q)}{8c_0}
    \cdot\frac{1}{\sqrt{2\pi}}
    \exp\left(-\frac{8c_0^2}{H(1-q)^2}\right)
    \geq\exp\left(-\frac{c_1}{H}\right),
    \label{Eq:Step_5}
\end{align}
for $c_1>0$ being a constant that only depends on
$d$ and $H_1$, where we used in the last step,
that for any $C>0$ we have
$\frac{\sqrt{H}}{C}\geq e^{-\frac{C'}{H}}$
for $H\in(0,H_1]$ and some constant $C'>0$.

\textit{Step 6: Piecing everything together.}
Combining \eqref{Eq:Step_1}, \eqref{Eq:Step_3},
\eqref{Eq:Step_4} and \eqref{Eq:Step_5} and recalling
the definition of $f$ in \eqref{def:f}, we obtain
\begin{align*}
    \p\left(\tau_{[0,1]^d}^H\in(1/3,2/3)^d\right)
    \geq \frac{1}{2}e^{-\frac{c_1}{H}}\geq \frac{1}{2}e^{-\frac{c_1}{f(n)}}=n^{-\frac{c_1}{\delta\ln(\ln(n))}
    -\frac{\ln(2)}{\ln(n)}}\geq n^{-1},
\end{align*}
where the last inequality holds for all sufficiently
large $n$, uniformly in $H\in[f(n),H_1]$, since
$\frac{c_1}{\delta\ln(\ln(n))}+\frac{\ln(2)}{\ln(n)}
\to0$ as $n\to\infty$.
    \end{proof}

We now combine the lower bound for the probability
of an interior maximum with the discretization
estimate to complete the proof of Case $\mathcal A_2$.
    
\begin{proof}[Proof of Proposition \ref{prop:discrete-lower-bounds}, Case $\mathcal A_2$]
First of all, we apply Lemma~\ref{Lem:Helpful_Lower_Bd}
with $m=n^2$ and $a=1$ and use $T_n\subseteq\Omega_{n,n^2}$, with $\Omega_{n,n^2}$ as in \eqref{eq:Def_Omega}, to obtain
\begin{align}
    (n^3+1)^d p_n^H
    &\geq
    \P\left(
        \tau_{[0,1]^d}^H\in(1/3,2/3)^d
    \right)
    -
    \P\left(e_{n^3}^H>n^{-H}\right).
    \label{eq:case2-combination}
\end{align}
For $H\geq f(n)$, we have
\[
    m^{-H}\leq(\ln(n))^{-2\delta}
    \qquad\text{and}\qquad
    \frac1H\leq
    \frac{\ln(n)}{\delta\ln(\ln(n))}.
\]
Consequently,
\begin{align*}
    m^{-H}\sqrt{\ln(nm)+\frac1H}
    &\leq
    (\ln(n))^{-2\delta}
    \sqrt{3\ln(n)+
    \frac{\ln(n)}{\delta\ln(\ln(n))}}\\
    &\leq c_0(\ln(n))^{1/2-2\delta}
    \longrightarrow0,
\end{align*}
since $\delta>1/4$.
Thus, the condition of
Lemma~\ref{Lem:Discretisation_Error}
with $a=1$ is satisfied uniformly for
$H\in[f(n),H_1]$ and all sufficiently
large $n$. By
Lemma~\ref{Lem:Discretisation_Error},
\begin{align*}
    \P\left(e_{n^3}^H>n^{-H}\right)
    \leq
    \exp\left(-\frac{n^{4H}}{8d^H}\right)
    \leq
    \exp\left(-\frac{(\ln(n))^{4\delta}}{8d}\right)\leq \frac{n^{-1}}{2}
\end{align*}
uniformly for $H\in[f(n),H_1]$ and
all sufficiently large $n$, where we used again that $\delta > 1/4$. \\
We next estimate the first term on the
right-hand side of \eqref{eq:case2-combination}.
By Lemma~\ref{Lem:Case2},
for all sufficiently large $n$,
\[
    \inf_{f(n)\leq H\leq H_1}
    \P\left(
        \tau_{[0,1]^d}^H\in(1/3,2/3)^d
    \right)
    \geq n^{-1}.
\]
By inserting these estimates into
\eqref{eq:case2-combination}, we obtain
\[
    p_n^H
    \geq
    \frac{n^{-1}}{2(n^3+1)^d}
    \geq c_1 n^{-4d}
\]
for some constant $c_1>0$,
uniformly for $H\in[f(n),H_1]$.
\end{proof}
\subsection{Proof of Lemma \ref{lem:interior-maximizers}}

The goal of this section is to prove
Lemma~\ref{lem:interior-maximizers}.
To this end, we decompose the fractional
Brownian field into two independent components:
a finite-dimensional Gaussian component
capturing its leading behavior as $H\uparrow1$
and a remainder process describing the
remaining fluctuations.
We then analyze these components to obtain
bounds for the probability that the maximum
is attained in the interior of $[0,1]^d$.

For this purpose, we introduce the following notation. For $i=1,\ldots,d$,
let $e_i$ denote the $i$-th coordinate vector, and set
$V_H := (B_{e_1}^H,\ldots,B_{e_d}^H)^T$ as well as
\[
    \Sigma_H := \bigl(\operatorname{Cov}(B_{e_i}^H, B_{e_j}^H)\bigr)_{i,j=1}^d
    \quad\text{and}\quad
    c_H(t) := \bigl(\operatorname{Cov}(B_{e_i}^H, B_t^H)\bigr)_{i=1}^d,
    \qquad t\in[0,1]^d.
\]
Note that $\Sigma_H = 2^{H-1}\Id_d+(1-2^{H-1})J_d$, where
$J_d\in\R^{d\times d}$ denotes the matrix with all entries equal to one.
A direct computation using $J_d^2=dJ_d$ shows that $\Sigma_H$ is
invertible with
\begin{align}
    \Sigma_H^{-1}
    = 2^{1-H}\Id_d
    - \frac{1-2^{H-1}}{2^{H-1}\left(1+(d-1)(1-2^{H-1})\right)}J_d .
    \label{eq:Sigma_invers}
\end{align}
Hence, we may define $m_H(t) := c_H(t)^T\Sigma_H^{-1}$ and introduce the
Gaussian regression remainder and its rescaled version,
\[
    R_t^H := B_t^H - m_H(t)V_H
    \quad\text{and}\quad
    Y_t^H := \frac{R_t^H}{\sqrt{1-H}},
    \qquad t\in[0,1]^d.
\] As
$(R^H, V_H)$ is jointly Gaussian and
$\operatorname{Cov}(R_t^H, B_{e_i}^H) = c_{H,i}(t) - (m_H(t)\Sigma_H)_i = 0$
for all $t\in[0,1]^d$ and $i=1,\ldots,d$, the process $R^H$ is independent
of $V_H$. 

\subsubsection{Uniform estimates for the regression remainder}

We begin by studying the rescaled regression remainder $Y^H$ as
$H\uparrow1$. We first establish uniform increment estimates, which allow
us to prove weak convergence in $C([0,1]^d)$. This convergence is then
used to derive uniform moment bounds for the supremum of $|Y^H|$. Our
approach is motivated by similar arguments for fractional Brownian
bridges in the one-dimensional setting (see, e.g.,
\cite{BisewskiDebickiRolski2022}). These results will subsequently be
used to estimate the probability of an interior maximum.

For the analysis of $R^H$, it is convenient to introduce the auxiliary
process
\begin{align*}
    U_t^H := B_t^H-\sum_{j=1}^d t_jB_{e_j}^H = B_t^H - t^TV_H,
    \qquad t\in[0,1]^d, 
\end{align*}
which is obtained from $R^H$ by replacing the regression coefficients
$m_H(t)$ by $t^T$. In contrast to $R^H$, the process $U^H$ is in general
not independent of $V_H$, so it cannot replace $R^H$ in the conditioning
argument used to prove Lemma~\ref{lem:interior-maximizers}. Its
covariance structure, however, is fully explicit. This makes $U^H$ a
convenient tool for understanding the behavior of $R^H$ for $H$ close to
$1$, as we will see in the following lemma.

All objects introduced so far, except for $Y^H$, are also well defined
for $H=1$, where $B^1$ is given by \eqref{eq:def-B1}. Indeed, since
$\Cov(B_s^1,B_t^1) = \langle s,t\rangle$, we have $c_1(t)=t$,
$\Sigma_1=\Id_d$ and $m_1(t)=t^T$.

\begin{Lemma}
\label{lem:increment-estimate}
For every $\alpha \in (0,1)$, there exist
$H_\alpha \in (0,1)$ and $C_\alpha < \infty$ such that
\[
\mathbb E
\left[
|Y_t^H-Y_s^H|^2
\right]
\le
C_\alpha \|t-s\|^{2\alpha}
\]
for all $H \in (H_\alpha,1)$ and all
$s,t \in [0,1]^d$.
\end{Lemma}

\begin{proof}
For the proof, we exploit the decomposition
\begin{align*}
    U_t^H-U_s^H = R_t^H-R_s^H+\bigl(m_H(t)-m_H(s)-(t-s)^T\bigr)V_H,
\end{align*}
valid for all $s,t\in[0,1]^d$, which implies 
\begin{align}
    \mathbb{E}\bigl[|Y_t^H-Y_s^H|^2\bigr]
    &= \frac{\mathbb{E}\bigl[|R_t^H-R_s^H|^2\bigr]}{1-H} \nonumber\\
    &\le \frac{\mathbb{E}\bigl[|R_t^H-R_s^H|^2\bigr]
      + \mathbb{E}\bigl[|(m_H(t)-m_H(s)-(t-s)^T)V_H|^2\bigr]}{1-H} \nonumber\\
    &= \frac{\mathbb{E}\bigl[|U_t^H-U_s^H|^2\bigr]}{1-H}, \label{eq:Y-by-U}
\end{align}
where we used the independence of $R^H$ and $V_H$ in the last step.
Since $U^1\equiv0$, we can
apply the mean value theorem with respect to the Hurst parameter and
thereby reduce the problem to establishing uniform bounds on the
derivative of the variance of the increments of $U^H$. To do so, we define
\begin{align}
    F_H(s,t) := \mathbb{E}\bigl[|U_t^H-U_s^H|^2\bigr]\quad \text{for } s,t\in[0,1]^d. \label{eq:dreirauten}
\end{align}

\textit{Step 1: Computation of $F_H$.}
Since
\begin{align*}
    U_t^H-U_s^H = B_t^H-B_s^H-\sum_{i=1}^d(t_i-s_i)B_{e_i}^H,
\end{align*}
expanding the square and using the covariance structure of the FBF yields
\begin{align}
    F_H(s,t)
    &= \E\bigl[|B_t^H-B_s^H|^2\bigr]
     - 2\Cov\Bigl(B_t^H-B_s^H,\sum_{i=1}^d(t_i-s_i)B_{e_i}^H\Bigr)
     + \E\Bigl[\Bigl|\sum_{i=1}^d(t_i-s_i)B_{e_i}^H\Bigr|^2\Bigr] \nonumber\\
    &= \|t-s\|^{2H}
     - \sum_{i=1}^d(t_i-s_i)\bigl(\|t\|^{2H}-\|s\|^{2H}
       -\|t-e_i\|^{2H}+\|s-e_i\|^{2H}\bigr) \nonumber\\
    &\quad + \bigl(1-2^{H-1}\bigr)\Bigl(\sum_{i=1}^d(t_i-s_i)\Bigr)^2
     + 2^{H-1}\|t-s\|^2,  \label{eq:F-explicit}
\end{align}
where we used that
$2\Cov(B_t^H-B_s^H,B_{e_i}^H) = \|t\|^{2H}-\|s\|^{2H}-\|t-e_i\|^{2H}+\|s-e_i\|^{2H}$
and that $\Cov(B_{e_i}^H,B_{e_j}^H)$ equals $1$ for $i=j$ and $1-2^{H-1}$
for $i\neq j$.

\textit{Step 2: Mean value theorem.}
Let $H\in(0,1)$. Since $h\mapsto F_h(s,t)$ is continuously differentiable
(see Step~3), the mean value theorem on $[H,1]$ yields the existence of some
$\theta=\theta(H,s,t)\in(H,1)$ such that
\begin{align}
    F_1(s,t)-F_H(s,t) = (1-H)f_\theta(s,t), \label{eq:mvt}
\end{align}
where $ f_h(s,t) := \partial_hF_h(s,t)$.
By \eqref{eq:def-B1}, we have $B_t^1=\langle t,\xi\rangle=\sum_{j=1}^d t_jB_{e_j}^1$ and hence $U_t^1=0$ for all $t\in[0,1]^d$, i.e.\ $F_1(s,t)=0$. Thus, \eqref{eq:mvt} yields
\begin{align}
    \frac{F_H(s,t)}{1-H} = -f_\theta(s,t). \label{eq:F-by-f}
\end{align}
Due to \eqref{eq:Y-by-U}, it is therefore sufficient to show that, for every $\alpha\in(0,1)$, there
exist $H_\alpha\in(0,1)$ and $C_\alpha<\infty$ such that
\begin{align}
    |f_h(s,t)|\le C_\alpha\|t-s\|^{2\alpha} \label{eq:f-bound}
\end{align}
for all $h\in(H_\alpha,1)$ and all $s,t\in[0,1]^d$.

\textit{Step 3: Differentiation of $F_h$.}
Define
\begin{align}
    \varphi_h(x) :=
    \begin{cases}
        \|x\|^{2h}\ln(\|x\|), & x\neq0,\\
        0, & x=0.
    \end{cases} \label{eq:Def_phi}
\end{align}
For every $x\in\R^d$, the map $h\mapsto\|x\|^{2h}$ is continuously
differentiable on $(0,\infty)$ with $\partial_h\|x\|^{2h} = 2\varphi_h(x)$.
In particular, $h\mapsto F_h(s,t)$ is continuously differentiable on
$(0,1]$, and differentiating \eqref{eq:F-explicit} with respect to $h$
yields
\begin{align}
    f_h(s,t)
    &= 2\varphi_h(t-s)
     - 2\sum_{i=1}^d(t_i-s_i)\bigl(\varphi_h(t)-\varphi_h(s)
       -\varphi_h(t-e_i)+\varphi_h(s-e_i)\bigr) \nonumber\\
    &\qquad + \ln(2)\,2^{h-1}\Bigl(\|t-s\|^2
       -\Bigl(\sum_{i=1}^d(t_i-s_i)\Bigr)^2\Bigr), \label{eq:f-explicit}
\end{align}
which implies
\begin{align}
     |f_h(s,t)| &\leq  2|\varphi_h(t-s)|
     + 2\sum_{i=1}^d|t_i-s_i|\left(\bigl|\varphi_h(t)-\varphi_h(s)\bigr|
       +\bigl|\varphi_h(t-e_i)-\varphi_h(s-e_i)\bigr|\right) \nonumber\\
       &\qquad+ d\ln(2)\|t-s\|^2, \label{eq:f-abs}
\end{align}
where we used $2^{h-1}\le1$ and that the difference of the nonnegative
terms $\|t-s\|^2$ and $\bigl(\sum_{i=1}^d(t_i-s_i)\bigr)^2$ is bounded by
$d\|t-s\|^2$ in absolute value, since the latter term is at most
$d\|t-s\|^2$ by the Cauchy--Schwarz inequality.
Thus, to establish \eqref{eq:f-bound}, it is enough to find a suitable bound on $\varphi_h$
and its increments, uniformly in $h$.

\textit{Step 4: Bounds on $\varphi_h$.}
Fix $\alpha\in(0,1)$ and set $H_\alpha := (1+\alpha)/2$.
In this step, we show that there exist constants $c_1,c_2<\infty$, depending only on
$d$ and $\alpha$, such that
\begin{align}
    |\varphi_h(x)|\le c_1\|x\|^{2\alpha}
    \qquad\text{and}\qquad
    |\varphi_h(x)-\varphi_h(y)|\le c_2\|x-y\| \label{eq:phi-bounds}
\end{align}
for all $h\in[H_\alpha,1]$ and $x,y\in[-1,1]^d$.

The first bound is trivial for $x=0$, so let $x\in[-1,1]^d\setminus\{0\}$.
In this case, we can rewrite the left-hand side of the first bound as
$|\varphi_h(x)|=\|x\|^{2\alpha}\,\|x\|^{2(h-\alpha)}|\ln(\|x\|)|$,
and we can estimate
\begin{align*}
     \left|\|x\|^{2(h-\alpha)}\ln(\|x\|)\right| \leq 
    \begin{cases}
        \|x\|^{1-\alpha}|\ln(\|x\|)|, & \|x\|\le1,\\
        d^{1-\alpha}\ln(\sqrt d), & 1<\|x\|\le\sqrt d.
    \end{cases}
\end{align*}
Here, we used
that $2(h-\alpha)\ge2(H_\alpha-\alpha)=1-\alpha>0$ and
$2(h-\alpha)\le2(1-\alpha)$ for $h\in[H_\alpha,1]$, together with the
monotonicity of $p\mapsto\|x\|^p$, which is non-increasing for
$\|x\|\le1$ and non-decreasing for $\|x\|>1$. Since the map $r\mapsto r^{1-\alpha}|\ln(r)|$ is continuous on $(0,1]$ and
satisfies $r^{1-\alpha}\ln(r)\to0$ as $r\downarrow0$, the right-hand side is thus bounded by some constant $c_1>0$ that only depends on $d$ and $\alpha$.

For the second bound in \eqref{eq:phi-bounds}, it suffices by the mean value theorem to bound
$\nabla\varphi_h$ uniformly on $[-1,1]^d$.
For $x\neq0$, we have
\begin{align*}
    \nabla\varphi_h(x) = \|x\|^{2h-2}x\left(1+2h\ln(\|x\|)\right),
\end{align*}
and hence
\begin{align*}
    \|\nabla\varphi_h(x)\|
    \le \|x\|^{2h-1}\left(1+2|\ln(\|x\|)|\right)
    \le
    \begin{cases}
        \|x\|^{\alpha}\left(1+2|\ln(\|x\|)|\right), & \|x\|\le1,\\
        \sqrt d\left(1+\ln(d)\right), & 1<\|x\|\le\sqrt d,
    \end{cases}
\end{align*}
where we argued
as for the first bound, using $\alpha\le2h-1\le1$. Moreover,
$|\varphi_h(x)|/\|x\| = \|x\|^{2h-1}|\ln(\|x\|)|\to0$ as $x\to0$, so
$\varphi_h$ is differentiable at $0$ with $\nabla\varphi_h(0)=0$.
Thus, $\|\nabla\varphi_h\|$ is bounded on $[-1,1]^d$ by some constant $c_2>0$ that only depends on $d$ and $\alpha$.
This proves the second bound in \eqref{eq:phi-bounds}.

\textit{Step 5: Conclusion.}
Let $s,t\in[0,1]^d$ and $h\in[H_\alpha,1]$. The points $t-s$, $t$, $s$,
$t-e_i$ and $s-e_i$ lie in $[-1,1]^d$, and $(t-e_i)-(s-e_i)=t-s$.
Hence, \eqref{eq:f-abs} yields
\begin{align*}
    |f_h(s,t)|
    &\le 2c_1\|t-s\|^{2\alpha}
     + 2\sum_{i=1}^d|t_i-s_i|\left(c_2\|t-s\|+c_2\|t-s\|\right)
     + d\ln(2)\|t-s\|^2\\
    &\le 2c_1\|t-s\|^{2\alpha}
     + \left(4dc_2+d\ln(2)\right)\|t-s\|^2\\
    &\le \left(2c_1+d^{1-\alpha}\left(4dc_2+d\ln(2)\right)\right)
       \|t-s\|^{2\alpha},
\end{align*}
where we used the triangle inequality together with \eqref{eq:phi-bounds} in the first step, $|t_i-s_i|\le\|t-s\|$ in the
second step, and $\|t-s\|\le\sqrt d$ together with $\alpha<1$ in the last
step. This proves \eqref{eq:f-bound} and hence the lemma.
\end{proof}

The following result combines the Kolmogorov--Chentsov
continuity theorem and its corresponding tightness
criterion; see \cite[Theorem~2.23 and
Corollary~14.9]{Kallenberg1997}.

\begin{Lemma}
\label{lem:kolmogorov-chentsov}
Let $X=\{X_t:t\in[0,1]^d\}$ be a real-valued
stochastic process. Suppose that there exist
$p>0$, $\beta>0$, and $C<\infty$ such that
\begin{align*}
    \E\bigl[|X_t-X_s|^p\bigr]
    \leq
    C\|t-s\|^{d+\beta},
    \qquad s,t\in[0,1]^d.
\end{align*}
Then $X$ admits a modification whose sample paths
are Hölder continuous of every order $\gamma<\frac{\beta}{p}$.
Moreover, if a family of processes
$\{X^\lambda\}_{\lambda\in\Lambda}$
satisfies the above estimate with the same
constants $p,\beta,C$, and if
$\{X^\lambda_{s_0}\}_{\lambda\in\Lambda}$
is tight for some $s_0\in[0,1]^d$,
then the laws of their continuous modifications
are tight in $C([0,1]^d)$.
\end{Lemma}

Combining Lemma~\ref{lem:kolmogorov-chentsov} with the uniform increment estimate from Lemma~\ref{lem:increment-estimate}, we now show that the rescaled regression remainder $Y^H$ converges weakly to a continuous Gaussian process as $H\uparrow1$.

\begin{Lemma}
\label{lem:weak-convergence-R}
There exists a centered continuous Gaussian process $(Y_t)_{t\in [0,1]^d}$
such that
\[
Y^H
=
\frac{R^H}{\sqrt{1-H}}
\Rightarrow
Y
\qquad
\text{in } C([0,1]^d), \text{ as } H \uparrow 1.
\]
\end{Lemma}
\begin{proof}

The idea of the proof is to establish convergence of the
finite-dimensional distributions to identify the limiting
Gaussian process. We then use the Kolmogorov--Chentsov
criterion from Lemma \ref{lem:kolmogorov-chentsov} to obtain tightness, which together with the
convergence of the finite-dimensional distributions
yields weak convergence in $C([0,1]^d)$.

For \(s,t\in [0,1]^d\), define
\[
    G_h(s,t)
    :=
    \Cov(R_s^h,R_t^h)
    =
    \Cov(B_s^h,B_t^h)
    -
    c_h(s)^T\Sigma_h^{-1}c_h(t),
\]
where the second equality follows from the definition of $R^h$ and the
independence of $R^h$ and $V_h$.
Recall that $\Cov(B_s^1,B_t^1)=\langle s,t\rangle$ by \eqref{eq:def-B1}, and hence $c_1(t)=t$ and $\Sigma_1=\Id_d$, so that $G_1(s,t)=\langle s,t\rangle-s^Tt=0$.

Moreover, the map $h\mapsto G_h(s,t)$ is continuously differentiable on
$(0,1]$. Indeed, we know that $\Cov(B_s^h,B_t^h)$ and the components of $c_h(s)$ and
$c_h(t)$ are linear combinations of terms of the form $\|x\|^{2h}$, which
are continuously differentiable in $h$ (see Step~3 in the proof of
Lemma~\ref{lem:increment-estimate}). Furthermore, by
\eqref{eq:Sigma_invers}, the coefficients of $\Sigma_h^{-1}$ are
continuously differentiable in $h\in(0,1]$. Consequently, by the mean
value theorem, the covariance function of $Y^H$
converges pointwise as follows
\begin{align}
    \Cov(Y_s^H,Y_t^H)
    &=
    \frac{G_H(s,t)}{1-H}\longrightarrow
    -\left.\partial_hG_h(s,t)\right|_{h=1}
    =:K(s,t) \label{eq:Def:K}
\end{align}
as \(H\uparrow1\).

Since \(Y^H\) is a centered Gaussian process, it follows that, for every
\(n\in\mathbb N\) and every \(t_1,\ldots,t_n\in [0,1]^d\), $ (Y_{t_1}^H,\ldots,Y_{t_n}^H)$
converges in distribution to a centered Gaussian vector with covariance
matrix $\bigl(K(t_i,t_j)\bigr)_{i,j=1}^n$.
Since $K$ is the pointwise limit of covariance
functions, it is symmetric and positive
semidefinite. Consequently, the limiting
finite-dimensional Gaussian distributions
are well-defined and consistent, and hence
define a centered Gaussian process
$Y=\{Y_t:t\in[0,1]^d\}$.

It remains to show that the laws of $Y^H$ are tight in
\(C([0,1]^d)\) for $H$ sufficiently close to $1$.
To do so, fix \(\alpha\in(0,1)\). By Lemma~\ref{lem:increment-estimate}, there
exist \(H_\alpha<1\) and \(C_\alpha<\infty\) such that
\begin{align*}
    \E\left[
        |Y_t^H-Y_s^H|^2
    \right]
    \leq
    C_\alpha\|t-s\|^{2\alpha},
    \qquad
    H\in(H_\alpha,1),\quad s,t\in [0,1]^d.
\end{align*}
Since $Y_t^H-Y_s^H$ is a centered Gaussian random
variable, we obtain for every $p \geq 2$
\begin{align*}
    \E\left[|Y_t^H-Y_s^H|^p\right]
    =\E\left[|Y_t^H-Y_s^H|^2\right]^{p/2}\E\left[|\zeta|^p\right],
    \qquad H\in(0,1),\ s,t\in[0,1]^d,
\end{align*}
where $\zeta\sim\mathcal N(0,1)$.
Choosing $p$ sufficiently large such that $\alpha p>d$ and writing
$\alpha p = d+\beta$ for some $\beta>0$, we therefore obtain
\begin{align*}
    \E\left[|Y_t^H-Y_s^H|^p\right]
    \le C_{p,\alpha}\|t-s\|^{\alpha p}
    = C_{p,\alpha}\|t-s\|^{d+\beta}
\end{align*}
for all $H\in(H_\alpha,1)$ and $s,t\in[0,1]^d$, with a constant $C_{p,\alpha}<\infty$ not depending on $H$, $s$ and $t$. Since moreover $Y_0^H=0$ for every $H$,
the family $\{Y^H : H\in(H_\alpha,1)\}$ satisfies the assumptions of
Lemma~\ref{lem:kolmogorov-chentsov}, and hence the laws of $Y^H$,
$H\in(H_\alpha,1)$, are tight in $C([0,1]^d)$.

Together with the convergence of the finite-dimensional distributions,
it follows that $Y^H\Rightarrow Y$ in $C([0,1]^d)$ as $H\uparrow1$,
where $Y$ may be chosen with continuous sample paths, since the limit
law is supported on $C([0,1]^d)$.
\end{proof}

We now use the weak convergence established in
the previous lemma to derive uniform bounds on
the moments of the supremum of $|Y^H|$ as $H\uparrow1$.
\begin{Lemma}
\label{lem:uniform-moments-Y}
For every $p\geq1$, there exist constants
$\Tilde{H}<1$ and $C_p>0$ such that
\[
    \sup_{H\in(\Tilde{H},1)}
    \E\left[
        \left(\sup_{t\in[0,1]^d}|Y_t^H|\right)^p
    \right]
    \leq C_p.
\]
\end{Lemma}

\begin{proof}
We apply the Borell--TIS inequality from Lemma~\ref{Borell-TIS}. To
this end, we first establish uniform bounds on the medians of
$\sup_{t\in[0,1]^d}|Y_t^H|$ and on the variances of $Y_t^H$ as
$H\uparrow1$, and then deduce a uniform bound on the expectations of
$\sup_{t\in[0,1]^d}|Y_t^H|$.

By Lemma~\ref{lem:weak-convergence-R}, we have $Y^H\Rightarrow Y$ in
$C([0,1]^d)$ as $H\uparrow1$. By the continuous mapping theorem, this
implies
\begin{align*}
    \sup_{t\in[0,1]^d}|Y_t^H|
    \Rightarrow
    \sup_{t\in[0,1]^d}|Y_t|.
\end{align*}
Since $\sup_{t\in[0,1]^d}|Y_t|<\infty$ almost surely, we may choose $M>0$
such that
\begin{align*}
    \P\bigg(\sup_{t\in[0,1]^d}|Y_t|\geq M\bigg)<\frac18.
\end{align*}
Since $[M,\infty)$ is closed, the Portmanteau theorem yields
\begin{align*}
    \limsup_{H\uparrow1}
    \P\bigg(\sup_{t\in[0,1]^d}|Y_t^H|\geq M\bigg)
    \leq
    \P\bigg(\sup_{t\in[0,1]^d}|Y_t|\geq M\bigg)
    <\frac18.
\end{align*}
Consequently, there exists $\Tilde{H}<1$ such that
\begin{align*}
    \sup_{H\in(\Tilde{H},1)}
    \P\bigg(\sup_{t\in[0,1]^d}|Y_t^H|>M\bigg)
    \leq\frac14.
\end{align*}
In particular,
\begin{align*}
    \P\bigg(\sup_{t\in[0,1]^d}|Y_t^H|\leq M\bigg)\geq\frac34
\end{align*}
for all $H\in(\Tilde{H},1)$. Thus, if $\operatorname{med}_H$ denotes a median of
$\sup_{t\in[0,1]^d}|Y_t^H|$, we have $\operatorname{med}_H\leq M$ uniformly in $H$. Moreover, since $Y_0^H=0$, Lemma~\ref{lem:increment-estimate} with
$\alpha=1/2$ implies
\begin{align*}
    \V[Y_t^H]
    =
    \E\left[|Y_t^H-Y_0^H|^2\right]
    \leq
    c_0\|t\|
    \leq c_0 d^{1/2}
\end{align*}
for some constant $c_0>0$ and all $H\in(\Tilde{H},1)$, after increasing $\Tilde{H}$ to $\max\{\Tilde{H},H_{1/2}\}$ if
necessary, where $H_{1/2}$ is the constant $H_\alpha$ from Lemma~\ref{lem:increment-estimate} with $\alpha=1/2$. Hence, there
exists $c_1>0$ such that
\begin{align*}
    \sup_{H\in(\Tilde{H},1)}\sup_{t\in[0,1]^d}\V[Y_t^H]\leq c_1.
\end{align*}
Next, we show that
\begin{align}
    \E\left[\sup_{t\in[0,1]^d}|Y_t^H|\right]
    \leq \operatorname{med}_H+\sqrt{2c_1\ln(2)}
    \leq M+\sqrt{2c_1\ln(2)} \label{eq:med_exp}
\end{align}
for all $H\in(\Tilde{H},1)$. Indeed, if we assume that the first inequality does not hold, there exists
$u>\sqrt{2c_1\ln(2)}$ with
$\operatorname{med}_H<\E[\sup_{t\in[0,1]^d}|Y_t^H|]-u$, and Lemma~\ref{Borell-TIS}
would yield
\begin{align*}
    \frac12
    \leq
    \P\bigg(\sup_{t\in[0,1]^d}|Y_t^H|\leq \operatorname{med}_H\bigg)
    \leq
    \P\bigg(\sup_{t\in[0,1]^d}|Y_t^H|
      -\E\bigg[\sup_{t\in[0,1]^d}|Y_t^H|\bigg]<-u\bigg)
    \leq
    e^{-\frac{u^2}{2c_1}}
    <\frac12,
\end{align*}
which is a contradiction.

Since $Y^H$ is a centered continuous Gaussian process, the Borell--TIS
inequality from Lemma~\ref{Borell-TIS} together with \eqref{eq:med_exp} now yields
\begin{align*}
    &\sup_{H\in(\Tilde{H},1)}
    \P\bigg(\sup_{t\in[0,1]^d}|Y_t^H|>M+\sqrt{2c_1\ln(2)}+u\bigg)\\
    &\qquad \leq
    \sup_{H\in(\Tilde{H},1)}
    \P\bigg(\sup_{t\in[0,1]^d}|Y_t^H|
      >\E\bigg[\sup_{t\in[0,1]^d}|Y_t^H|\bigg]+u\bigg)\leq
    \exp\left(-\frac{u^2}{2c_1}\right)
\end{align*}
for every $u\geq0$.
Finally, for every $p\geq1$, the tail integration formula gives
\begin{align*}
    \E\left[\left(\sup_{t\in[0,1]^d}|Y_t^H|\right)^p\right]
    \leq C_p<\infty,
\end{align*}
where $C_p$ is independent of $H$.
\end{proof}

The preceding lemma, together with the independence of the process $Y^H$
and the random vector $V_H$, will already be enough to prove the upper bound
in Lemma~\ref{lem:interior-maximizers}.

\subsubsection{Interior maxima of the limiting process}

Having established the weak convergence of $Y^H$ to $Y$, we now turn to
the properties of the limiting process. Our goal is to show that $Y$
attains its maximum in the interior of $[0,1]^d$ with positive
probability. To this end, we compute the covariance function of $Y$
explicitly and use it to construct a function in the reproducing kernel
Hilbert space $\mathscr H_Y$ of $Y$ which is strictly larger at the
center of $[0,1]^d$ than outside of $(1/3, 2/3)^d$. Together with the support
theorem for Gaussian measures, this yields
Lemma~\ref{lem:positive-interior-maximum} below. For the computation of the
covariance function, it is convenient to work with $U^H$ instead of
$R^H$. The following lemma shows that both processes have the same limit
after rescaling.

\begin{Lemma}
\label{lem:U-convergence}
As $H\uparrow1$,
\begin{align*}
    \sup_{t\in[0,1]^d}
    \left|\frac{R_t^H-U_t^H}{\sqrt{1-H}}\right|
    \xrightarrow{\mathbb P}0.
\end{align*}
Consequently,
\begin{align*}
    \frac{U^H}{\sqrt{1-H}} \Rightarrow Y
    \qquad\text{in }C([0,1]^d).
\end{align*}
\end{Lemma}

\begin{proof}
By the definitions of $R^H$ and $U^H$, we have
\begin{align*}
    R_t^H-U_t^H = \left(t^T-m_H(t)\right)V_H.
\end{align*}
Since $m_1(t)=t^T$, we apply the mean value theorem to the map
$h\mapsto m_h(t)=c_h(t)^T\Sigma_h^{-1}$ on $[H,1]$. By the product rule,
\begin{align*}
    \partial_hm_h(t)
    = \left(\partial_hc_h(t)\right)^T\Sigma_h^{-1}
    + c_h(t)^T\,\partial_h\Sigma_h^{-1},
\end{align*}
so it suffices to show that $c_h(t)$, $\Sigma_h^{-1}$ and their
derivatives with respect to $h$ are bounded uniformly in $t\in[0,1]^d$ and
$h\in[1/2,1]$.

Indeed, the components of $c_h(t)$ are linear combinations of terms of
the form $\|x\|^{2h}$ with $x\in\{t,t-e_i,e_i\}\subseteq[-1,1]^d$. Their
derivatives with respect to $h$ were computed in Step~3 in the proof of
Lemma~\ref{lem:increment-estimate}, and the explicit form shows that they
are jointly continuous in $(x,h)\in[-1,1]^d\times[1/2,1]$ and therefore
bounded on this compact set. Furthermore, by \eqref{eq:Sigma_invers}, the
coefficients of $\Sigma_h^{-1}$ are continuously differentiable in
$h\in(0,1]$ and hence, together with their derivatives, bounded on
$[1/2,1]$.

Hence, there exists a constant $c_0>0$ such that
\begin{align}
    \sup_{t\in[0,1]^d}\|t^T-m_H(t)\| \le c_0(1-H) \label{eq:O(1-H)}
\end{align}
for all $H\in[1/2,1)$. Consequently,
\begin{align*}
    \sup_{t\in[0,1]^d}
    \left|\frac{R_t^H-U_t^H}{\sqrt{1-H}}\right|
    \leq
    \frac{1}{\sqrt{1-H}}\sup_{t\in[0,1]^d}\|t^T-m_H(t)\|\,\|V_H\|
    \leq
    c_0\sqrt{1-H}\,\|V_H\|.
\end{align*}
Since $\E\|V_H\|^2 = \sum_{j=1}^d\E\bigl[(B_{e_j}^H)^2\bigr] = d$, the
right-hand side converges to $0$ in $L^2$, and hence in probability, as
$H\uparrow1$. The second assertion follows from Lemma~\ref{lem:weak-convergence-R} and the first assertion by a version of Slutsky's theorem for metric spaces \cite[Theorem~3.1]{Billingsley1999}.
\end{proof}

Using Lemma~\ref{lem:U-convergence}, we now compute the covariance
function $K$ of $Y$ from \eqref{eq:Def:K} explicitly. Since the variance of the
increments of $U^H$ has already been computed and differentiated with
respect to $H$ in the proof of Lemma~\ref{lem:increment-estimate}, this
allows us to express $K$ in terms of the function $f_1$ from
\eqref{eq:f-explicit}.

\begin{Lemma}
\label{lem:covariance-Y}
For $s,t\in[0,1]^d$, the function $K$ from \eqref{eq:Def:K}, i.e.\ the
covariance function of the limiting process $Y$, is given by
\begin{align*}
    K(s,t) = \frac12\bigl(f_1(s,t)-f_1(0,s)-f_1(0,t)\bigr),
\end{align*}
with $f_1$ as in \eqref{eq:f-explicit}.
\end{Lemma}

\begin{proof}
Since $U_0^H=0$, the identity
$\Cov(X,Z)=\frac12\bigl(\V[X]+\V[Z]-\V[X-Z]\bigr)$ yields
\begin{align}
    \Cov\bigl(U_s^H,U_t^H\bigr)
    = \frac12\bigl(F_H(0,s)+F_H(0,t)-F_H(s,t)\bigr), \label{eq:Cov_U}
\end{align}
where $F_H$ is given in \eqref{eq:dreirauten}.
As in the proof of Lemma~\ref{lem:increment-estimate}, the mean value
theorem together with $F_1=0$ and the continuity of $h\mapsto f_h$ implies
that the right-hand side of \eqref{eq:Cov_U} divided by $1-H$ converges to
$\frac12\bigl(f_1(s,t)-f_1(0,s)-f_1(0,t)\bigr)$ as $H\uparrow1$. Since
$U^H/\sqrt{1-H}\Rightarrow Y$ by Lemma~\ref{lem:U-convergence} and all
processes are centered Gaussian, the left-hand side of \eqref{eq:Cov_U} divided by $1-H$
converges to $\Cov(Y_s,Y_t)=K(s,t)$.
\end{proof}

We now use the explicit form of $K$ to show that $Y$ attains its maximum
in the interior of $[0,1]^d$ with positive probability. Let
$\mathscr H_Y$ denote the reproducing kernel Hilbert space (RKHS) of $Y$,
i.e.\ the completion of the linear span of $\{K(t,\cdot):t\in[0,1]^d\}$
with respect to the inner product
$\langle K(s,\cdot),K(t,\cdot)\rangle_{\mathscr H_Y}=K(s,t)$, see
\cite[Section~2.1]{vanderVaartvanZanten2008}. Since $Y$ has continuous
sample paths, the support theorem
\cite[Lemma~5.1 and Theorem~2.1]{vanderVaartvanZanten2008} implies that
\begin{align}
    \P\bigg(\sup_{t\in[0,1]^d}|Y_t-w(t)|<\varepsilon\bigg)>0
    \label{eq:support_theorem}
\end{align}
for every $w\in\mathscr H_Y$ and every $\varepsilon>0$. It therefore
suffices to construct a function in $\mathscr H_Y$ whose value at $t_0$
strictly exceeds its values on $A$.

\begin{Lemma}
\label{lem:rkhs-interior}
With $t_0$ and $A$ as in \eqref{eq:def-t0-A}, let, for $r\in(0,1/2)$,
\begin{align*}
    g_r(t) := K(t,t_0)
    - \frac12\bigl(K(t,t_0+re_1)+K(t,t_0-re_1)\bigr),
    \qquad t\in[0,1]^d.
\end{align*}
Then $g_r\in\mathscr H_Y$ for every $r\in(0,1/2)$, and there exists an
$r\in(0,1/12]$ such that
\begin{align*}
    g_r(t_0) > \sup_{t\in A}g_r(t).
\end{align*}
\end{Lemma}

\begin{proof}
Since $t_0$ and $t_0\pm re_1$ lie in $[0,1]^d$, the functions
$K(\cdot,t_0)$ and $K(\cdot,t_0\pm re_1)$ belong to $\mathscr H_Y$ by
definition of the reproducing kernel Hilbert space. As $\mathscr H_Y$ is
a linear space, it follows that $g_r\in\mathscr H_Y$. \\
In the following two steps, we bound $\sup_{t\in A}g_r(t)$ from above and
$g_r(t_0)$ from below. In both steps, the idea is to apply Taylor's theorem
with respect to the first component $s_1$ of $s=(s_1,\ldots,s_d)$, and we
denote by $\partial_{s_1}$ the corresponding partial derivative.

\textit{Step 1: Upper bound on $\sup_{t\in A}g_r(t)$.}
We first show that, for every $t\in A$, the map $s\mapsto K(t,s)$ is twice
continuously differentiable in a neighborhood of the ball
$\{s\in\R^d:\|s-t_0\|\le r\}$ with bounded second derivative.
By Lemma~\ref{lem:covariance-Y}, we have
\begin{align*}
    K(t,s) = \frac12\bigl(f_1(t,s)-f_1(0,t)-f_1(0,s)\bigr),
    \qquad s,t\in[0,1]^d.
\end{align*}
By \eqref{eq:f-explicit}, the map $s\mapsto K(t,s)$ is therefore the sum
of a polynomial in $s$ of degree at most two and a linear combination of
the functions
\begin{align*}
    \varphi_1(s-t),\quad \varphi_1(s),\quad \varphi_1(s-e_i),
    \qquad i=1,\ldots,d,
\end{align*}
with coefficients that are polynomials in $s$ of degree at most one. The
coefficients of all these polynomials depend on $t$, but are bounded
uniformly in $t\in[0,1]^d$.
Since $\varphi_1$ is smooth on $\R^d\setminus\{0\}$, its first and second
derivatives are bounded on every compact subset of $\R^d\setminus\{0\}$,
in particular on
\begin{align*}
    D:=\{x\in\R^d:1/12\le\|x\|\le\sqrt d+1\}.
\end{align*}
Hence, if $s-t$, $s$ and $s-e_i$ lie in $D$, the map $s\mapsto K(t,s)$ is
twice continuously differentiable near $s$, and
$|\partial_{s_1}^2K(t,s)|$ is bounded by a constant $c_0>0$ that depends
only on $d$.

Now let $r\in(0,1/12]$, $t\in A$ and $s\in\R^d$ with $\|s-t_0\|\le r$.
Since $t\in A$, at least one coordinate satisfies $|t_i-1/2|\ge1/6$, so
that $\|t-t_0\|\ge1/6$. Moreover, $\|t_0\|=\|t_0-e_i\|=\sqrt d/2\ge1/2$.
Consequently,
\begin{align*}
    \|s-t\|\ge\frac16-r\ge\frac1{12},
    \qquad
    \|s\|\ge\frac12-r\ge\frac1{12},
    \qquad
    \|s-e_i\|\ge\frac12-r\ge\frac1{12},
\end{align*}
and, by the triangle inequality, all three norms are bounded by $\sqrt d/2+\frac{1}{12}\le\sqrt d+1$. Thus, $s-t$, $s$ and
$s-e_i$ lie in $D$ for every $s$ in the ball
$\{s\in\R^d:\|s-t_0\|\le r\}$, which in particular contains the points
$t_0$ and $t_0\pm re_1$ appearing in the definition of $g_r$. Hence, the map
$s\mapsto K(t,s)$ is twice continuously differentiable in a neighborhood of
this ball, and Taylor's theorem yields
\begin{align}
    |g_r(t)| &= \Bigl|K(t,t_0)-\frac12\bigl(K(t,t_0+re_1)+K(t,t_0-re_1)\bigr)\Bigr| \le \frac{r^2}{2}\sup_{\|s-t_0\|\le r}
    \bigl|\partial_{s_1}^2K(t,s)\bigr|
    \le \frac{c_0}{2}r^2.
    \label{eq:second-difference}
\end{align}

\textit{Step 2: Lower bound on $g_r(t_0)$.}
For $t=t_0$, we cannot argue as in Step~1, since the map
$s\mapsto K(t_0,s)$ contains a term that is not twice continuously
differentiable at $s=t_0$, namely $\varphi_1(s-t_0)$. By
Lemma~\ref{lem:covariance-Y} and \eqref{eq:f-explicit}, this term occurs
exactly once in $K(t_0,s)$, with prefactor $1$. However, the map
\begin{align}
    s\mapsto K(t_0,s)-\varphi_1(s-t_0) \label{eq:map}
\end{align}
is again, as in Step~1, the sum of a polynomial in $s$ of degree at most
two and a linear combination of the functions $\varphi_1(s)$ and
$\varphi_1(s-e_i)$, $i=1,\ldots,d$, with coefficients that are
polynomials in $s$ of degree at most one. In particular, it no longer
contains a term with a singularity at $s=t_0$.

More precisely, let $r\in(0,1/12]$ and $s\in\R^d$ with
$\|s-t_0\|\le r$. As shown in Step~1, the points $s$ and $s-e_i$ lie in
$D$. Hence, the map in \eqref{eq:map} is twice continuously
differentiable in a neighborhood of the ball
$\{s\in\R^d:\|s-t_0\|\le r\}$, and its second partial derivative with
respect to $s_1$ is bounded on this ball by a constant $c_1>0$ that
depends only on $d$. Applying Taylor's theorem as in Step~1
to this map and using the definition of $g_r$, we obtain
\begin{align*}
    \Bigl|g_r(t_0)-\Bigl(\varphi_1(0)
    -\frac12\bigl(\varphi_1(re_1)+\varphi_1(-re_1)\bigr)\Bigr)\Bigr|
    \le\frac{c_1}{2}r^2 . 
\end{align*}
Since $\varphi_1(0)=0$ and $\varphi_1(\pm re_1)=r^2\ln(r)$, we have
$\varphi_1(0)-\frac12\bigl(\varphi_1(re_1)+\varphi_1(-re_1)\bigr)=-r^2\ln(r)=r^2|\ln(r)|$. Consequently,
\begin{align}
    g_r(t_0)\ge r^2|\ln(r)|-\frac{c_1}{2}r^2 .  \label{eq:step2_g_t_0}
\end{align}

Combining the inequalities \eqref{eq:second-difference} and \eqref{eq:step2_g_t_0} from Steps~1 and~2 yields
\begin{align*}
    g_r(t_0)-\sup_{t\in A}g_r(t)\ge r^2\Bigl(|\ln(r)|-\frac{c_0 + c_1}{2}\Bigr),
\end{align*}
and choosing $r\in(0,1/12]$ such that $|\ln(r)|>\frac{c_0+c_1}{2}$ completes the proof.
\end{proof}

We now combine the function constructed in
Lemma~\ref{lem:rkhs-interior} with the support theorem to show that the
limiting process $Y$ attains its maximum in the interior of $[0,1]^d$
with positive probability. Moreover, we show that this property persists
under sufficiently small linear perturbations and extends to the
approximating processes $Y^H$ as $H\uparrow1$.

Throughout, we define the $\operatorname{argmax}$ of a continuous function on
a compact subset of $\R^d$ to be its lexicographically smallest maximizer
whenever the maximum is not attained uniquely.

\begin{Lemma}
\label{lem:positive-interior-maximum}
There exist constants $\delta_0>0$ and $p_0>0$
such that, for every $u\in\R^d$ with
$\|u\|<\delta_0$,
\begin{equation}
    \mathbb P\left(
        \operatorname*{argmax}_{t\in[0,1]^d}
        \bigl(Y_t+\langle u,t\rangle\bigr)
        \in(1/3,2/3)^d
    \right)
    \geq p_0.
    \label{lem:positive-interior-maximum1}
\end{equation}
Moreover, for every such $u$,
\begin{equation}
    \liminf_{H\uparrow1}
    \mathbb P\left(
        \operatorname*{argmax}_{t\in[0,1]^d}
        \bigl(Y_t^H+m_H(t)u\bigr)
        \in(1/3,2/3)^d
    \right)
    \geq p_0.
    \label{lem:positive-interior-maximum2}
\end{equation}
\end{Lemma}

\begin{proof}
    {\it Step 1: Construction of a suitable event.}
     Let $r$ and $g_r$ be as in Lemma~\ref{lem:rkhs-interior}, and set
    \begin{align*}
        \psi := \frac{g_r}{g_r(t_0)-\sup_{t\in A}g_r(t)}.
    \end{align*}
    Then $\psi\in\mathscr H_Y$ and
    $\psi(t_0)-\sup_{t\in A}\psi(t)=1$.
   Hence, by the support theorem \eqref{eq:support_theorem} with $\varepsilon=1/4$,
\begin{align*}
    p_0:=\mathbb P\left(
        \sup_{t\in[0,1]^d}|Y_t-\psi(t)|<\frac14
    \right)>0.
\end{align*}
    Denote the event inside this probability by $E$.
    On $E$, we have
    \[
        Y_{t_0}>\psi(t_0)-\frac14,
        \qquad
        \sup_{t\in A}Y_t<\sup_{t\in A}\psi(t)+\frac14,
    \]
    and therefore
    \[
        Y_{t_0}-\sup_{t\in A}Y_t
        >\psi(t_0)-\sup_{t\in A}\psi(t)-\frac12
        =\frac12.
    \]

    {\it Step 2: Stability under small perturbations.}
    Let $\delta_0:=1/(4\sqrt d)$ and let
    $u\in\R^d$ with $\|u\|<\delta_0$.
    For every $t\in[0,1]^d$,
    \[
        |\langle u,t_0-t\rangle|
        \leq\sqrt d\|u\|\leq \frac14.
    \]
    Hence, on $E$,
\[
\begin{aligned}
    Y_{t_0}+\langle u,t_0\rangle
    -\sup_{t\in A}
    \bigl(Y_t+\langle u,t\rangle\bigr)  &=
    Y_{t_0}
    -\sup_{t\in A}
    \bigl(Y_t
    -\langle u,t_0-t\rangle\bigr)\\
    &\geq Y_{t_0}-\sup_{t\in A}Y_t - \frac{1}{4}
    >\frac14.
\end{aligned}
\]
 Since $t_0\in(1/3,2/3)^d$, every maximizer of $Y_t+\langle u,t\rangle$ lies in $(1/3,2/3)^d$ whenever $Y_{t_0}+\langle u,t_0\rangle>\sup_{t\in A}(Y_t+\langle u,t\rangle)$. Together with the previous estimate, this yields
\begin{align}
    p_0=\P(E)
    &\leq \P\bigg(Y_{t_0}+\langle u,t_0\rangle-\sup_{t\in A}\bigl(Y_t+\langle u,t\rangle\bigr)>\frac14\bigg) \notag\\
    &\leq \P\bigg(\operatorname*{argmax}_{t\in[0,1]^d}(Y_t+\langle u,t\rangle)\in(1/3,2/3)^d\bigg),
    \label{eq:interior-max-chain}
\end{align}
which proves \eqref{lem:positive-interior-maximum1}.

    {\it Step 3: Passage to the approximating processes.}
    By \eqref{eq:O(1-H)}, we have
    \begin{align*}
        \sup_{t\in[0,1]^d}\bigl|m_H(t)u-\langle u,t\rangle\bigr|
        \le \|u\|\sup_{t\in[0,1]^d}\|m_H(t)-t^T\|
        \le c_0(1-H)\|u\|
        \longrightarrow0,
        \qquad\text{as }H\uparrow1.
    \end{align*}
    Therefore, by Lemma~\ref{lem:weak-convergence-R} and \cite[Theorem~3.1]{Billingsley1999},
    \[
        Y^H+m_H(\cdot)u
        \Rightarrow Y+\langle u,\cdot\rangle
        \qquad\text{in }C([0,1]^d).
    \]

Define the open set
\begin{align*}
    \mathcal O:=
    \left\{
        f\in C([0,1]^d):
        f(t_0)>
        \sup_{t\in A}f(t)+\frac14
    \right\}.
\end{align*}
    Since every function in $\mathcal O$
    attains its maximum in $(1/3,2/3)^d$,
    the Portmanteau theorem yields
    \[
    \begin{aligned}
        &\liminf_{H\uparrow1}
        \mathbb P\left(
            \operatorname*{argmax}_{t\in[0,1]^d}
            (Y_t^H+m_H(t)u)
            \in(1/3,2/3)^d
        \right)\\
        &\quad\geq
        \liminf_{H\uparrow1}
        \mathbb P\left(
            Y^H+m_H(\cdot)u
            \in\mathcal O
        \right)\geq
        \mathbb P\left(
            Y+\langle u,\cdot\rangle
            \in\mathcal O
        \right)
        \geq p_0,
    \end{aligned}
    \]
    by \eqref{eq:interior-max-chain} in Step 2.
\end{proof}

\subsubsection{Proof of Lemma~\ref{lem:interior-maximizers}}

We are now ready to establish the desired lower bound
for the probability of an interior maximum as $H\uparrow1$.
The main idea is to use the Gaussian regression
decomposition and condition on the finite-dimensional
Gaussian vector $V_H$. Combining this with the
positive probability of an interior maximum established
in the previous lemma, we obtain a lower bound of
order $(1-H)^{d/2}$.

\begin{proof}[Proof of Lemma \ref{lem:interior-maximizers}]
    Since $R^H$ and $V_H$
    are independent, the decomposition
    \[
        \frac{B_t^H}{\sqrt{1-H}}
        =
        Y_t^H+
        m_H(t)\frac{V_H}{\sqrt{1-H}}
    \]
    allows us to condition on $V_H$.

    \textit{Proof of the lower bound.}
For $u\in\R^d$, define
    \[
        q_H(u):=
        \P\left(
            \operatorname*{argmax}_{t\in[0,1]^d}
            \bigl(Y_t^H+m_H(t)u\bigr)
            \in(1/3,2/3)^d
        \right).
    \]
    Since multiplication by the positive constant $\frac{1}{\sqrt{1-H}}$
    does not change the location of the maximum,
    independence of $Y^H$ and $V_H$ yields
    \[
        \P\left(
            \tau^H_{[0,1]^d}\in(1/3,2/3)^d
        \right)
        =
        \int_{\R^d}
        \phi_H(z)\,
        q_H\left(\frac{z}{\sqrt{1-H}}\right)
        \,dz,
    \]
    where $\phi_H$ denotes the density of
    $V_H\sim \mathcal{N}(0,\Sigma_H)$. 
    Substituting $z=\sqrt{1-H}\,u$, we obtain
    \begin{align}
        \P\left(
            \tau^H_{[0,1]^d}\in(1/3,2/3)^d
        \right)
        =
        (1-H)^{d/2}
        \int_{\R^d}
        \phi_H(\sqrt{1-H}\,u)q_H(u)\,du.
        \label{Ausintegriert}
    \end{align}

    Since $\phi_H$ is the density of $\mathcal{N}(0,\Sigma_H)$ and
$\Sigma_H\to\Id_d$ as $H\uparrow1$, which implies $\det\Sigma_H\to1$ and
$\Sigma_H^{-1}\to\Id_d$, it follows that
    \begin{align}
        \phi_H(\sqrt{1-H}\,u)
        \longrightarrow
        (2\pi)^{-d/2}
        \label{Limit}
    \end{align}
    for every fixed $u\in\R^d$ as $H\uparrow1$.
    
Let $\delta_0>0$ and $p_0>0$ be the constants
from Lemma~\ref{lem:positive-interior-maximum},
and let $
    B(0,\delta_0)
    :=
    \{u\in\R^d:\|u\|<\delta_0\}$.
    By using Fatou's lemma, \eqref{Ausintegriert} and \eqref{Limit} we obtain
    \begin{align*}
        \liminf_{H\uparrow1}
        \frac{
            \P\left(
                \tau^H_{[0,1]^d}
                \in(1/3,2/3)^d
            \right)
        }{(1-H)^{d/2}}&\geq
        \liminf_{H\uparrow1}
        \int_{B(0,\delta_0)}
        \phi_H(\sqrt{1-H}\,u)q_H(u)\,du\\
        &\geq
        \int_{B(0,\delta_0)}
        \liminf_{H\uparrow1}
        \left(
            \phi_H(\sqrt{1-H}\,u)q_H(u)
        \right)\,du\\
        &\geq
        (2\pi)^{-d/2}
        \int_{B(0,\delta_0)}
        \liminf_{H\uparrow1}q_H(u)\,du\\
        &\geq
        (2\pi)^{-d/2}p_0\,|B(0,\delta_0)|
        >0,
    \end{align*}
    where the fourth inequality follows from
    \eqref{lem:positive-interior-maximum2}.
    This proves the claim.

\textit{Proof of the upper bound.}
Recall the sets $G_n$ and $I_n$ from \eqref{eq:G_I}. For $u\in\R^d$, define
   \begin{align*}
    q_{H,n}(u):=
    \P\left(
        \operatorname*{argmax}_{t\in G_n}
        \bigl(Y_t^H+m_H(t)u\bigr)
        \in I_n
    \right).
\end{align*}
    Using the Gaussian decomposition and
    conditioning on $V_H$, we obtain
    \begin{align}
        \P(\tau_{G_n}^H\in I_n)
        &=
        \int_{\R^d}
        \phi_H(z)\,
        q_{H,n}\left(
            \frac{z}{\sqrt{1-H}}
        \right)\,dz
        \notag\\
        &=
        (1-H)^{d/2}
        \int_{\R^d}
        \phi_H(\sqrt{1-H}\,u)
        q_{H,n}(u)\,du,
        \label{eq:discrete-interior-integral}
    \end{align}
    where we used the substitution $z = \sqrt{1-H}u$ in the last step.
    We now estimate $q_{H,n}(u)$.
   Fix $u\in\R^d$ and suppose that the maximum of
\begin{align*}
    Y_s^H+m_H(s)u,
    \qquad s\in G_n,
\end{align*}
is attained at some $t\in I_n$.
Choose the corner $v\in\{0,1\}^d
    \subset G_n$ by setting
    \[
        v_i=
        \begin{cases}
            1, & u_i\geq0,\\
            0, & u_i<0.
        \end{cases}
    \]
  Since $t\in I_n\subset[1/3,2/3]^d$,
    we have
    \[
        \langle v-t,u\rangle
        \geq \frac13\sum_{i=1}^d|u_i|
        \geq \frac13\|u\|.
    \]
  Consequently,
\begin{align*}
    &\bigl(m_H(v)-m_H(t)\bigr)u
    =
    \langle v-t,u\rangle
    +\bigl(m_H(v)-v^T\bigr)u
    -\bigl(m_H(t)-t^T\bigr)u\\
    &\qquad \geq
    \left(\frac13-2c_0(1-H)\right)\|u\|\geq\frac16\|u\|
\end{align*}
for all $H\in[1/2,1)$ with $c_0(1-H)\le\frac1{12}$, where we also used \eqref{eq:O(1-H)} in the first
inequality.
Since the maximum is attained at $t$,
\[
    Y_t^H+m_H(t)u
    \geq
    Y_v^H+m_H(v)u.
\]
Hence,
\begin{align*}
    \frac16\|u\|
    &\leq
    \bigl(m_H(v)-m_H(t)\bigr)u\leq Y_t^H-Y_v^H\leq
    2\sup_{s\in[0,1]^d}|Y_s^H|.
\end{align*}
    The above considerations thus show that 
    \[
        q_{H,n}(u)
        \leq
        \P\left(
            \sup_{s\in[0,1]^d}|Y_s^H|
            \geq\frac{\|u\|}{12}
        \right).
    \]

      Since $\Sigma_H\to\Id_d$ as $H\uparrow1$,
    the Gaussian densities $\phi_H$ are uniformly
    bounded by $c_1$ for $H$ sufficiently close to $1$.
    Therefore, by
   \eqref{eq:discrete-interior-integral},
\begin{align*}
    \P(\tau_{G_n}^H\in I_n)
    &\leq
    c_1(1-H)^{d/2}
    \int_{\R^d}
    \P\left(
        \sup_{s\in[0,1]^d}|Y_s^H|
        \geq\frac{\|u\|}{12}
    \right)\,du\\
    &=
    c_1(1-H)^{d/2}
    \E\left[
        \int_{\R^d}
        \mathbf{1}_{\{
            \|u\|\leq
            12\cdot \sup_{s\in[0,1]^d}|Y_s^H|
        \}}\,du
    \right]\\
    &=
    c_1(1-H)^{d/2}
    12^d\operatorname{Vol}(B(0,1))
    \E\left[
        \left(
            \sup_{s\in[0,1]^d}|Y_s^H|
        \right)^d
    \right]\\
    &\leq c_2(1-H)^{d/2},
\end{align*}
    for some constant $c_2 > 0$, where we used Fubini's theorem and
    Lemma~\ref{lem:uniform-moments-Y}.
    Choosing $H_2<1$ sufficiently close to $1$ such that all of the above
    estimates hold for $H\in(H_2,1)$, in particular $H_2\geq\Tilde H$ with
    $\Tilde H$ from Lemma~\ref{lem:uniform-moments-Y}, completes the proof.
\end{proof}

\subsubsection*{Declaration of AI use}
We used AI tools (ChatGPT, Claude) for additional checks of the proofs and for improving the wording. Moreover, we used ChatGPT for brainstorming on how to refine Lemma~\ref{Lem:First_Upper_Bound}; the idea underlying Lemma~\ref{Lem:First_Upper_Bound_H_close_1} arose from this brainstorming. Apart from this, the mathematical questions, ideas, results and proofs are due to the authors, who take full responsibility for the content of this paper.



\newcommand{\etalchar}[1]{$^{#1}$}


\end{document}